\documentclass[pdflatex,sn-mathphys-num]{sn-jnl}

\usepackage[utf8]{inputenc}
\usepackage[T1]{fontenc}
\usepackage{lmodern}
\usepackage{amsmath,amssymb,amsthm,mathtools,mathrsfs}
\usepackage{array}
\usepackage{booktabs}
\usepackage{enumitem}
\setlist[enumerate]{itemsep=2pt,topsep=3pt}
\usepackage{tikz}
\usetikzlibrary{arrows.meta,positioning,decorations.pathreplacing}
\usepackage{microtype}
\DeclareMicrotypeSet*[expansion]{bodytext}{encoding=T1,family={rm*},size={normalsize,small}}

\theoremstyle{thmstyleone}
\newtheorem{theorem}{Theorem}
\newtheorem{lemma}[theorem]{Lemma}
\newtheorem{proposition}[theorem]{Proposition}
\newtheorem{corollary}[theorem]{Corollary}

\theoremstyle{thmstyletwo}
\newtheorem{remark}[theorem]{Remark}

\numberwithin{equation}{section}

\newcommand{\dd}{\,\mathrm{d}}
\newcommand{\ii}{\mathrm{i}}
\newcommand{\ee}{\mathrm{e}}
\newcommand{\schemeE}{\mathrm{E}}
\allowdisplaybreaks[1]

\title[Stability of explicit boundary integral methods for the heat equation]{Stability of high-order explicit boundary integral methods for the heat equation}

\author[1]{\fnm{Haocheng} \sur{Wang}}\email{whc23@mails.tsinghua.edu.cn}
\author*[2]{\fnm{Jun} \sur{Wang}}\email{jwang2020@tsinghua.edu.cn}

\affil[1]{\orgdiv{Qiuzhen College}, \orgname{Tsinghua University}, \orgaddress{\city{Beijing}, \postcode{100084}, \country{China}}}

\affil*[2]{\orgdiv{Yau Mathematical Sciences Center}, \orgname{Tsinghua University}, \orgaddress{\city{Beijing}, \postcode{100084}, \country{China}}}

\abstract{We study the stability of Adams--Bashforth (AB) schemes for the Volterra boundary integral equation associated with the interior Dirichlet problem for the heat equation in dimension $d\ge2$.
On the unit ball, we use spherical harmonics and a spectral integral representation involving Bessel functions to derive a necessary and sufficient condition for long-time $L^2$ stability and an exact formula for the optimal stability constant.
For AB schemes of any order, we prove uniform stability for all step sizes up to any fixed upper bound below the critical step size. We show that the critical step size can be found by solving scalar equations for finitely many modes.
For low-order schemes on the unit disk, we give explicit stable step sizes and stability constants, together with numerical values of the critical step sizes.
In particular, the forward Euler scheme is unconditionally stable for all time on the unit ball in every dimension. Its explicit stability bound has the asymptotically optimal growth rate $\Theta(h^{d/2})$ as the step size $h$ tends to infinity.
Every higher-order AB scheme has a finite critical step size.
On general bounded $C^2$ domains, we establish a step-size-independent finite-time bound of $4\ee^{\lambda T}$ in $\ell^p(L^r)$ for $1\le p,r\le\infty$ and show that exponential growth in time is unavoidable in general for higher-order schemes.
Finally, we analyze a fully discrete scheme on the unit disk and prove that it requires no CFL condition coupling the time step to the spatial mesh size.}



\begin{document}

\maketitle

\section{Introduction}
\label{sec:intro}

On a smooth bounded domain $D\subset\mathbb{R}^d$ with $d\ge2$, consider the interior Dirichlet problem for the heat equation
\[
  \partial_t u-\Delta u=F \quad\text{in } D\times(0,\infty),
  \qquad u=g \quad\text{on } \Gamma\times(0,\infty),
  \qquad u(\cdot,0)=u_0 \quad\text{in } D,
\]
where $\Gamma=\partial D$. Subtract the free-space heat potentials due to the initial data $u_0$ and the source $F$, and denote the resulting boundary data by $f$.
We represent the remaining solution by a double-layer heat potential. By the interior jump relation, its density $\sigma$ satisfies the Volterra boundary integral equation of the second kind~\citep{Barnett2019}
\begin{equation}
  \label{eq:bie}
  -\frac{1}{2}\sigma(\boldsymbol{x},t)
  + \int_0^t \int_\Gamma \frac{\partial G(\boldsymbol{x}-\boldsymbol{y},t-\tau)}{\partial \boldsymbol{\nu}(\boldsymbol{y})}
    \,\sigma(\boldsymbol{y},\tau)\dd s(\boldsymbol{y})\dd\tau
  = f(\boldsymbol{x},t),
  \qquad \boldsymbol{x}\in\Gamma,\quad t>0.
\end{equation}
Here $G$ is the heat kernel and $\boldsymbol{\nu}$ is the outward unit normal.
This formulation requires solving for the density only on the boundary. Fast algorithms allow efficient evaluation of the history integral~\citep{Greengard1990,Greengard1991,Wang2018,Wang2019,Wang2019Moving}.
Each explicit time step uses the entire history of the density. For a given time step, can we bound the effect of perturbations in the data on the density independently of the number of steps? This is the question of long-time stability that we study.

We first discretize in time and leave the spatial variables continuous. For a step size $h>0$, set $t_n=nh$ and $f_n=f(\cdot,t_n)$, and take $\sigma_m=0$ for $m<0$.
For an integer $q\ge0$, let $L_i^{(q)}$ be the Lagrange basis polynomial associated with the node $-i$ among the nodes $0,-1,\dots,-q$.
On each panel $I_j=[t_{j-1},t_j]$, $j\ge1$, we extrapolate the density from the left endpoint and the preceding $q$ nodes by setting
\begin{equation}
  \label{eq:panel-recon}
  \tilde{\sigma}_j(\boldsymbol{y},\tau)
  := \sum_{i=0}^q L_i^{(q)}\!\left(\frac{\tau-t_{j-1}}{h}\right)\sigma_{j-1-i}(\boldsymbol{y}),
  \qquad (\boldsymbol{y},\tau)\in\Gamma\times I_j .
\end{equation}
Substituting this extrapolant into~\eqref{eq:bie} and integrating exactly on each panel yields the explicit Adams--Bashforth (AB) product-integration scheme $\schemeE_q$
\begin{equation}
  \label{eq:ab-scheme}
  \sigma_n(\boldsymbol{x})
  = 2\sum_{j=1}^n\int_{I_j}\int_\Gamma
      \frac{\partial G(\boldsymbol{x}-\boldsymbol{y},t_n-\tau)}{\partial \boldsymbol{\nu}(\boldsymbol{y})}
      \,\tilde{\sigma}_j(\boldsymbol{y},\tau)\dd s(\boldsymbol{y})\dd\tau
    -2f_n(\boldsymbol{x}),
  \qquad \boldsymbol{x}\in\Gamma,\quad n\ge0.
\end{equation}
The initial step is $\sigma_0=-2f_0$. For $q=0$, the density is constant on each panel at its left endpoint value, giving the forward Euler (FE) scheme~\citep[Eq.~(13)]{Barnett2019}.

Related work includes high-order quadrature and time stepping for heat potentials~\citep{Tausch2009,Wang2019Moving,Wang2025}, mapping properties of parabolic layer potentials~\citep{Costabel1990,Hofmann2003,Brugger2022}, and collocation, convolution quadrature, and stability analysis for Volterra equations~\citep{Brunner2004,Lubich1985,Lubich1988,Blank1995,Izzo2018,Messina2017}.
For the FE discretization of~\eqref{eq:bie} on the unit disk, Barnett et al.~\citep[Theorems~13, 19, and 30 and Corollaries~15 and 17]{Barnett2019} proved stability of all nonzero Fourier modes for arbitrary step sizes. With the zero mode included, $0<h\le1$ suffices for long-time $L^2$ stability.
On higher-dimensional unit balls and on general bounded convex domains with $C^1$ boundary, they obtained finite-time bounds in $L^2$ and $L^\infty$, respectively, with constants that depend on the final time.
The first and third questions in their concluding section concern long-time stability of FE on higher-dimensional balls and the stability of higher-order explicit schemes, respectively~\citep[p.~735]{Barnett2019}.
We prove long-time stability of FE for every positive step size on the unit ball in any dimension $d\ge2$ and give a necessary and sufficient condition for long-time stability of AB schemes of arbitrary order.
We also give a partial answer to their fourth question, which asks whether the convexity assumption can be relaxed.
We prove finite-time stability of AB schemes of arbitrary order on general bounded $C^2$ domains, including nonconvex domains. For each fixed final time $T>0$, the bound is uniform over all step sizes $h>0$ and step counts $N$ satisfying $Nh\le T$.

Let $\boldsymbol{\sigma}=(\sigma_0,\dots,\sigma_N)^\top$ and $\boldsymbol{f}=(f_0,\dots,f_N)^\top$ collect the densities and data at the time nodes.
Grouping the panel contributions in~\eqref{eq:ab-scheme} by time lag gives the convolution equation $\mathcal{M}\boldsymbol{\sigma}=\boldsymbol{f}$, where $\mathcal{M}$ is a lower triangular block Toeplitz operator.
We first study long-time $L^2$ stability of the Adams--Bashforth scheme on the unit ball $\mathbb{B}^d$. For a given step size $h>0$, we ask whether there is a constant $C$ independent of the total number of steps $N$ such that
\[
  \|\boldsymbol{\sigma}\|_2 \le C\|\boldsymbol{f}\|_2,
\]
where $\|\cdot\|_2$ denotes the $L^2$ norm with discrete time and continuous space. Our main results are as follows.

\emph{Long-time stability on the unit ball.} Using spherical harmonics and a spectral integral representation in terms of Bessel functions, we derive a necessary and sufficient condition for stability of the AB scheme on the unit ball in any dimension.
For spherical harmonics of degree $\ell$, let $\mathcal{M}_\ell$ be the modal convolution matrix and let $M_\ell(\xi;h)$ denote the symbol of the Toeplitz matrix $-\mathcal{M}_\ell$. The scheme is stable if and only if
\[
  \inf_{\ell\ge0} M_\ell(-1;h)>0,
\]
and the optimal stability constant is the reciprocal of this infimum. We also prove that all spherical harmonic modes of sufficiently high degree are stable for every step size.
This reduces the determination of the critical step size $h_q^*$ to scalar root finding for finitely many modes.
For each $0<H<h_q^*$, stability is uniform over $0<h\le H$. For low-order schemes on the unit disk,
we give explicit ranges of stable step sizes and the corresponding stability constants. We compute the critical step size and identify the first unstable mode by numerical root finding.

\emph{Forward Euler.} This scheme is \emph{unconditionally stable} on the unit ball in every dimension.
For each fixed step size $h>0$, we give an explicit long-time stability constant and show that it is asymptotically equivalent to the optimal constant as $h\to\infty$, with growth rate $\Theta(h^{d/2})$. Every AB scheme of order two or higher has a finite critical step size.

\emph{General $C^2$ domains.} We obtain the step-size-independent finite-time bound
\[
  \|\boldsymbol{\sigma}\|_{\ell^p(L^r(\Gamma))}
  \le 4\ee^{\lambda T}
  \|\boldsymbol{f}\|_{\ell^p(L^r(\Gamma))},
  \qquad 1\le p,r\le\infty,\quad Nh\le T,
\]
where $\lambda$ depends only on the geometry of the domain and the extrapolation degree.
For higher-order schemes, we show that exponential growth in the final time cannot in general be replaced by subexponential growth.

The remainder of the paper is organized as follows.
Section~\ref{sec:formulation} introduces the notation and writes the AB scheme as a block Toeplitz convolution equation.
Section~\ref{sec:disk} uses spherical harmonics and a spectral integral representation involving Bessel functions to study the minimum real part of the modal convolution symbols on the unit ball.
Section~\ref{sec:exact-characterization} establishes the stability criterion, derives bounds on stable step sizes, and gives a method for computing the critical step size.
Section~\ref{sec:ball-euler} proves unconditional stability of forward Euler and analyzes the large-step asymptotics of its stability constant.
Section~\ref{sec:finite-time} treats finite-time stability on general bounded $C^2$ domains.
Section~\ref{sec:nystrom} analyzes a fully discrete scheme on the unit disk and proves that it requires no CFL condition.
Section~\ref{sec:AI} gives a clear statement on how the AI tools were used during the development of this work.
Section~\ref{sec:conclusions} summarizes the results and discusses open questions.
Appendix~\ref{app:disk-tech} proves the technical estimates used in Section~\ref{sec:exact-characterization}.

\section{Problem formulation and mathematical preliminaries}
\label{sec:formulation}

We work in the complex Hilbert space $X = L^2(\Gamma)$. On $X$ we use the inner product and norm
\[
  \langle u, v \rangle_X := \int_\Gamma u(\boldsymbol{x})\overline{v(\boldsymbol{x})}\dd s(\boldsymbol{x}),
  \qquad
  \|u\| := \langle u, u \rangle_X^{1/2}.
\]
We extend $\boldsymbol{v}=(v_0,\dots,v_N)^\top\in X^{N+1}$ by zero for $n>N$ and write
\[
  \|\boldsymbol{v}\|_2 := \|\boldsymbol{v}\|_{\ell^2(\mathbb{Z}_{\ge 0};\,X)}
  = \left(\sum_{n=0}^N\|v_n\|_X^2\right)^{1/2}.
\]
\emph{Norm conventions.} Unless a subscript indicates otherwise, $\|\cdot\|$ denotes the norm on $X$ or the operator norm in $\mathcal{B}(X)$. For the product space $X^{N+1}$ we show the subscript explicitly, as in $\|\cdot\|_{\mathcal{B}(X^{N+1})}$. For data in $L^2(\Gamma)$ or $L^\infty(\Gamma)$, nodal identities involving $\boldsymbol{x} \in \Gamma$ are understood as equalities in the corresponding function space, or equivalently for almost every $\boldsymbol{x} \in \Gamma$.

The $d$-dimensional heat kernel is
\begin{equation}
  \label{eq:heat-kernel}
  G(\boldsymbol{x}, t) := \frac{1}{(4\pi t)^{d/2}}\,\ee^{-|\boldsymbol{x}|^2/(4t)}, \qquad \boldsymbol{x} \in \mathbb{R}^d,\; t > 0.
\end{equation}
Define the spatial double-layer operator $\mathcal{D}(t) : X \to X$ for $t > 0$ by
\begin{equation}
  \label{eq:D-op}
  (\mathcal{D}(t)v)(\boldsymbol{x})
  := \int_\Gamma \frac{\partial G(\boldsymbol{x} - \boldsymbol{y}, t)}{\partial \boldsymbol{\nu}(\boldsymbol{y})}\, v(\boldsymbol{y})\dd s(\boldsymbol{y}),
  \qquad \boldsymbol{x} \in \Gamma.
\end{equation}
Differentiating the $d$-dimensional heat kernel~\eqref{eq:heat-kernel} gives
\begin{equation}
  \label{eq:kernel-D}
  \frac{\partial G(\boldsymbol{x} - \boldsymbol{y}, t)}{\partial \boldsymbol{\nu}(\boldsymbol{y})}
  = \frac{(\boldsymbol{x} - \boldsymbol{y})\cdot \boldsymbol{\nu}(\boldsymbol{y})}{2t(4\pi t)^{d/2}}\,\ee^{-|\boldsymbol{x} - \boldsymbol{y}|^2/(4t)},
  \qquad \boldsymbol{x}, \boldsymbol{y} \in \Gamma,\; t > 0.
\end{equation}

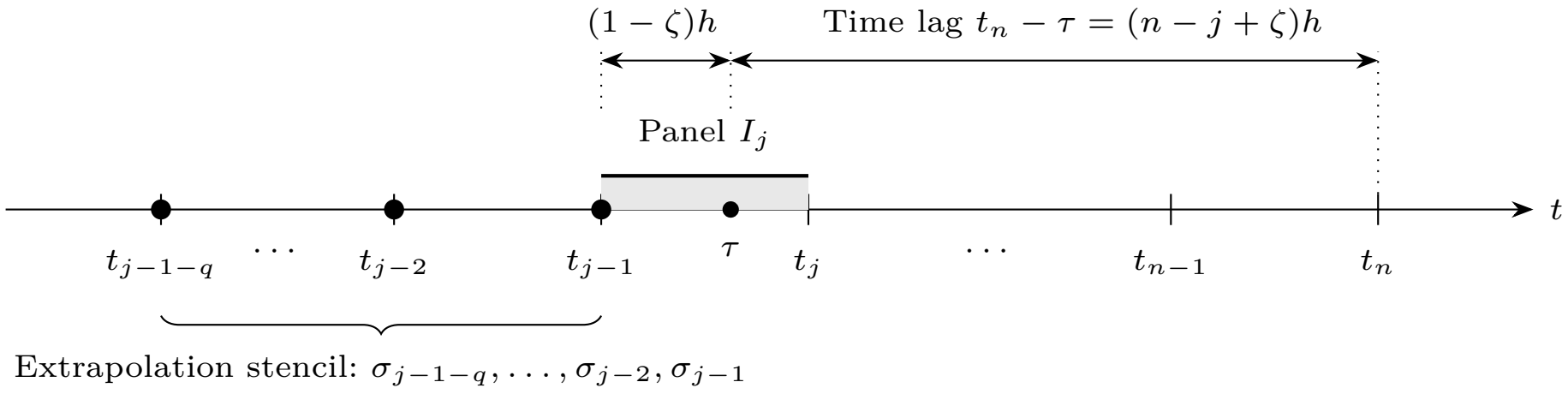
\begin{figure}[htbp]
\centering
\begin{tikzpicture}[>=Stealth, font=\footnotesize]
  \draw[->] (-0.4,0) -- (11.4,0) node[right] {$t$};

  \foreach \x/\lab in {0.8/$t_{j-1-q}$, 2.6/$t_{j-2}$, 4.2/$t_{j-1}$, 5.8/$t_j$, 8.6/$t_{n-1}$, 10.2/$t_n$} {
    \draw (\x,0.12) -- (\x,-0.12) node[below=2pt] {\lab};
  }
  \node at (1.7,-0.32) {$\cdots$};
  \node at (7.2,-0.32) {$\cdots$};

  \fill[gray!18] (4.2,0) rectangle (5.8,0.26);
  \draw[thick] (4.2,0.26) -- (5.8,0.26);
  \node[above=2pt] at (5.0,0.26) {Panel $I_j$};

  \foreach \x in {0.8, 2.6, 4.2} {
    \fill (\x,0) circle (2.2pt);
  }
  \draw[decorate, decoration={brace, amplitude=4pt, mirror}]
    (0.8,-0.82) -- (4.2,-0.82)
    node[midway, below=5pt] {Extrapolation stencil: $\sigma_{j-1-q}, \dots, \sigma_{j-2}, \sigma_{j-1}$};

  \fill[black] (5.2,0) circle (1.8pt);
  \node[below=2pt] at (5.2,-0.06) {$\tau$};
  \draw[<->] (4.2,1.15) -- (5.2,1.15) node[midway, above=1pt, xshift=-3pt] {$(1-\zeta)h$};
  \draw[<->] (5.2,1.15) -- (10.2,1.15) node[midway, above=1pt, xshift=4pt] {Time lag $t_n - \tau = (n-j+\zeta)h$};
  \draw[dotted] (4.2,0.78) -- (4.2,1.22);
  \draw[dotted] (5.2,0.78) -- (5.2,1.22);
  \draw[dotted] (10.2,0.12) -- (10.2,1.22);
\end{tikzpicture}
\caption{Extrapolation stencil and time lag for $\schemeE_q$ on panel $I_j$, $j \ge 1$. At step $t_n$, consider the panel $I_j = [t_{j-1}, t_j]$, $1 \le j \le n$. The point $\tau = t_j - \zeta h$ with $\zeta \in [0, 1]$ precedes $t_n$ by $(n-j+\zeta)h$ and lies a distance $(1-\zeta)h$ from the left endpoint $t_{j-1}$. With $\sigma_m = 0$ for $m < 0$, the density is extrapolated from $q+1$ nodes ending at the left endpoint.}
\label{fig:stencil}
\end{figure}

Let $\mathbb{R}_+ := (0, \infty)$. For a kernel $\mathcal{D}$ in the Bochner space $L^1(\mathbb{R}_+; \mathcal{B}(X))$, we denote its $L^1$ norm by
\[
  \|\mathcal{D}\|_{L^1} := \|\mathcal{D}\|_{L^1(\mathbb{R}_+;\,\mathcal{B}(X))}
  = \int_0^\infty \|\mathcal{D}(t)\|_{\mathcal{B}(X)}\dd t.
\]
The Lagrange basis polynomials in the extrapolation formula~\eqref{eq:panel-recon} are
\begin{equation}
  \label{eq:lagrange-def}
  L_i^{(q)}(x) := \prod_{\substack{0 \le r \le q \\ r \ne i}} \frac{x + r}{r - i},
  \qquad 0\le i\le q,\quad x\in\mathbb{R},
  \qquad L_0^{(0)} \equiv 1.
\end{equation}
In operator notation the Volterra equation~\eqref{eq:bie} reads $-\frac{1}{2}\sigma(t) + \int_0^t \mathcal{D}(t-\tau)\sigma(\tau)\dd\tau = f(t)$, and the Adams--Bashforth scheme~\eqref{eq:ab-scheme} becomes
\begin{equation}
  \label{eq:ab-scheme-op}
  -\frac{1}{2}\sigma_n
    + \sum_{j=1}^n \int_{I_j} \mathcal{D}(t_n - \tau)\tilde{\sigma}_j(\tau)\dd\tau = f_n,
  \qquad 1 \le n \le N,
\end{equation}
with the initial equation $-\frac{1}{2}\sigma_0 = f_0$. At time $t_n = nh$, on each panel $I_j = [t_{j-1}, t_j]$ with $1 \le j \le n$, we set $\tau = t_j - \zeta h$, where $\zeta \in [0, 1]$ is the dimensionless distance from the right endpoint. The time lag in the kernel and the argument of the extrapolation polynomial are then
\[
  t_n - \tau = (t_n - t_j) + \zeta h = (n - j + \zeta)h,
  \qquad
  \frac{\tau - t_{j-1}}{h} = 1 - \zeta,
\]
as shown in Figure~\ref{fig:stencil}. We substitute~\eqref{eq:panel-recon} into~\eqref{eq:ab-scheme-op}, use the zero-history convention $\sigma_m := 0$ for $m < 0$, and group terms by the lag $k = n - (j - 1 - i)$. On $X^{N+1}$ this gives the lower triangular block Toeplitz convolution operator $\mathcal{M}$ defined by
\begin{equation}
  \label{eq:Mh-def}
  (\mathcal{M}\boldsymbol{\sigma})_n = (\mathcal{M}^{(q)}\boldsymbol{\sigma})_n := -\frac{1}{2}\sigma_n + \sum_{j=1}^n \mathcal{V}_j\,\sigma_{n-j},
  \qquad 0 \le n \le N,
\end{equation}
where the operator-valued convolution weights are
\begin{equation}
  \label{eq:Vql-def}
  \mathcal{V}_j = \mathcal{V}_j^{(q)} := h \sum_{i=0}^{\min\{q,\,j-1\}}
  \int_0^1 \mathcal{D}\bigl((j-1-i+\zeta)h\bigr) L_i^{(q)}(1-\zeta)\dd\zeta \in \mathcal{B}(X),
  \qquad j \ge 1.
\end{equation}
When there is no risk of confusion, we suppress the dependence of $\mathcal{M}$, $\mathcal{V}_j$, and the corresponding modal quantities in Section~\ref{sec:disk} on the step size $h$, the number of steps $N$, the extrapolation degree $q$, and the dimension $d$. We can now write~\eqref{eq:ab-scheme-op} as the convolution system
\begin{equation}
  \label{eq:mature-conv}
  \mathcal{M}\boldsymbol{\sigma} = \boldsymbol{f},
  \qquad
  \boldsymbol{\sigma} = (\sigma_0, \dots, \sigma_N)^\top,\;
  \boldsymbol{f} = (f_0, \dots, f_N)^\top \in X^{N+1}.
\end{equation}
For $q = 0$ we have $L_0^{(0)} \equiv 1$, so the forward Euler weights reduce to
\[
  \mathcal{V}_j^{(0)} = \int_{(j-1)h}^{jh} \mathcal{D}(t)\dd t, \qquad j \ge 1.
\]

If $\mathcal{D} \in L^1(\mathbb{R}_+; \mathcal{B}(X))$, then each weight $\mathcal{V}_j \in \mathcal{B}(X)$ is bounded. Since $\mathcal{M}$ is block lower triangular with diagonal blocks $-\frac{1}{2}I$, it is invertible on each finite product $X^{N+1}$. We call $\schemeE_q$ \emph{stable} at step size $h > 0$ (in the long-time $\ell^2(L^2)$ sense) if there is a constant $C > 0$ independent of $N$ such that $\|\boldsymbol{\sigma}\|_2 \le C\|\boldsymbol{f}\|_2$ for every $N \ge 0$ and all $\boldsymbol{f} \in X^{N+1}$. Equivalently,
\[
  \sup_{N \ge 0} \|\mathcal{M}^{-1}\|_{\mathcal{B}(X^{N+1})} < \infty,
\]
and the optimal stability constant is $\sup_{N \ge 0} \|\mathcal{M}^{-1}\|_{\mathcal{B}(X^{N+1})}$.

We will use the Lebesgue constant of the extrapolation basis~\eqref{eq:lagrange-def} repeatedly. For $q \in \mathbb{Z}_{\ge 0}$ and $0 \le i \le q$, it follows from~\eqref{eq:lagrange-def} that $|L_i^{(q)}(x)|$ is nondecreasing on $[0, 1]$ and attains its maximum at $x = 1$, where $|L_i^{(q)}(1)| = \binom{q+1}{i+1}$. Thus
\begin{equation}
  \label{eq:lambda-q}
  \Lambda_q := \sup_{x \in [0, 1]} \sum_{i=0}^q \bigl|L_i^{(q)}(x)\bigr|
  = \sum_{i=0}^q \binom{q+1}{i+1}
  = 2^{q+1} - 1.
\end{equation}

\begin{remark}[Independence of the starting procedure]
\label{rem:startup-independence}
For $q\ge1$, any starting procedure may supply the density on the first $q$ panels and the nodal values $\sigma_0,\dots,\sigma_{q-1}$. Once we absorb the known starting history into the right-hand side, the equations for $n=q,\dots,N$ still have the form~\eqref{eq:mature-conv}. We therefore analyze the stability of this convolution system without prescribing a particular starting procedure.
\end{remark}

\section{Analysis of the convolution symbol on the unit ball}
\label{sec:disk}

\subsection{Spherical harmonic decomposition}
\label{subsec:disk-fourier}

Rotational invariance of the unit sphere reduces the operator-valued convolution equation~\eqref{eq:mature-conv} on the $d$-dimensional unit ball $\mathbb{B}^d$, $d \ge 2$, to a family of independent scalar convolution equations.

For $D = \mathbb{B}^d$, the space $X := L^2(\mathbb{S}^{d-1})$ has an orthonormal basis of spherical harmonics $\{Y_{\ell,k} : \ell \ge 0,\; 1 \le k \le a_{\ell,d}\}$, where $a_{\ell,d}$ is the dimension of the space of spherical harmonics on $\mathbb{S}^{d-1}$ of degree $\ell$. For $d = 2$ this is the usual Fourier basis. In this basis the action of $\mathcal{D}(t)$ is diagonal~\citep{Barnett2019},
\[
  \mathcal{D}(t)Y_{\ell,k} = -\gamma_{\ell,d}(t)Y_{\ell,k},
  \qquad t > 0,
\]
where the real-valued \emph{modal kernel} $\gamma_{\ell,d}(t)$ depends on the degree $\ell$ and dimension $d$ but is independent of the multiplicity index. It is given by
\begin{equation}
  \label{eq:disk-modal-kernel}
  \gamma_{\ell,d}(t)
  := \frac{\omega_{d-1}}{2t(4\pi t)^{d/2}}\int_{-1}^{1}
     (1 - u)\,\ee^{-(1 - u)/(2t)} P_{\ell,d-1}(u)(1 - u^2)^{(d-3)/2}\dd u,
  \qquad t > 0.
\end{equation}
Here $\omega_j = |\mathbb{S}^{j-1}| = 2\pi^{j/2}/\Gamma(j/2)$ is the surface area of the unit sphere $\mathbb{S}^{j-1}$, and $P_{\ell,d-1}$ is the Gegenbauer polynomial
\begin{align}\label{eq:gegenbauer-def}
  P_{\ell,d-1}(x) = \frac{(-1)^{\ell}}{2^\ell} \frac{\Gamma(\frac{d-1}{2})}{\Gamma(\ell + \frac{d-1}{2})}
  \frac{1}{(1-x^2)^{(d-3)/2}} \frac{\mathrm{d}^\ell}{\mathrm{d}x^\ell}(1-x^2)^{\ell + (d-3)/2}.
\end{align}
For $d = 2$ this is the Chebyshev polynomial of the first kind, $P_{\ell,1}(\cos\theta) = \cos(\ell\theta)$.
For all $\ell \ge 0$ and $t > 0$, the modal kernels $\gamma_{\ell,d}$ satisfy
\[
\gamma_{0,d}(t) > 0,\qquad |\gamma_{\ell,d}(t)| \le \gamma_{0,d}(t),\qquad \int_0^\infty \gamma_{0,d}(t)\dd t = \frac{1}{2}.
\]
Thus, for every $v = \sum_{\ell=0}^\infty \sum_{k=1}^{a_{\ell,d}} v_{\ell,k} Y_{\ell,k} \in X$, Parseval's identity gives
\[
\|\mathcal{D}(t)v\|^2 = \sum_{\ell=0}^\infty \sum_{k=1}^{a_{\ell,d}} |\gamma_{\ell,d}(t)|^2 |v_{\ell,k}|^2
\le \gamma_{0,d}(t)^2 \sum_{\ell=0}^\infty \sum_{k=1}^{a_{\ell,d}} |v_{\ell,k}|^2 = \gamma_{0,d}(t)^2 \|v\|^2.
\]
Since $\|Y_{0,1}\| = 1$, the choice $v = Y_{0,1}$ shows that $\|\mathcal{D}(t)\| = \gamma_{0,d}(t)$. Consequently,
\begin{equation}
  \label{eq:disk-D-L1}
  \|\mathcal{D}\|_{L^1}
  = \int_0^\infty \|\mathcal{D}(t)\|\dd t
  = \int_0^\infty \gamma_{0,d}(t)\dd t
  = \frac{1}{2} < \infty.
\end{equation}
In particular, $\mathcal{D} \in L^1(\mathbb{R}_+; \mathcal{B}(X))$. Thus the convolution weights $\mathcal{V}_j \in \mathcal{B}(X)$ are well defined, and this integrability also controls the contribution of the starting history in Remark~\ref{rem:startup-independence} on the unit ball.

We now decouple~\eqref{eq:mature-conv} by spherical harmonic degree. By the definition of $\mathcal{V}_j$ in~\eqref{eq:Vql-def}, each $\mathcal{V}_j$ is diagonal in the same basis, with $\mathcal{V}_j Y_{\ell,k} = w_{\ell,j} Y_{\ell,k}$ and scalar convolution weights
\begin{equation}
  \label{eq:disk-wlm-def}
  w_{\ell,j} := -h\sum_{i=0}^{\min\{q,\,j-1\}}
    \int_0^1 \gamma_{\ell,d}\bigl((j - 1 - i + \zeta)h\bigr) L_i^{(q)}(1 - \zeta)\dd\zeta,
  \qquad j \ge 1.
\end{equation}
At each step, expand the density and the right-hand side in the orthonormal basis of $X$,
\[
  \sigma_n = \sum_{\ell=0}^\infty \sum_{k=1}^{a_{\ell,d}} \sigma_n^{\ell,k} Y_{\ell,k},
  \qquad
  f_n = \sum_{\ell=0}^\infty \sum_{k=1}^{a_{\ell,d}} f_n^{\ell,k} Y_{\ell,k},
  \qquad 0 \le n \le N,
\]
where $\sigma_n^{\ell,k} := \langle \sigma_n, Y_{\ell,k}\rangle_X$ and $f_n^{\ell,k} := \langle f_n, Y_{\ell,k}\rangle_X$. Substitution into~\eqref{eq:mature-conv} and comparison of the coefficients of $Y_{\ell,k}$ give an independent scalar convolution equation for each $(\ell, k)$,
\begin{equation}
  \label{eq:disk-modal-conv}
  -\frac{1}{2}\sigma_n^{\ell,k} + \sum_{j=1}^n w_{\ell,j}\sigma_{n-j}^{\ell,k} = f_n^{\ell,k},
  \qquad 0 \le n \le N.
\end{equation}
With the column vectors $\boldsymbol{\sigma}^{\ell,k} := (\sigma_0^{\ell,k}, \dots, \sigma_N^{\ell,k})^\top$ and $\boldsymbol{f}^{\ell,k} := (f_0^{\ell,k}, \dots, f_N^{\ell,k})^\top \in \mathbb{C}^{N+1}$, equation~\eqref{eq:disk-modal-conv} reads $\mathcal{M}_\ell \boldsymbol{\sigma}^{\ell,k} = \boldsymbol{f}^{\ell,k}$. Here $\mathcal{M}_\ell \in \mathbb{C}^{(N+1)\times(N+1)}$ is the lower triangular Toeplitz matrix representing $\mathcal{M}$ on each mode of degree $\ell$,
\[
  \mathcal{M}_\ell :=
  \begin{bmatrix}
    -\frac{1}{2} & 0 & \cdots & 0 \\
    w_{\ell,1} & -\frac{1}{2} & \ddots & \vdots \\
    \vdots & \ddots & \ddots & 0 \\
    w_{\ell,N} & \cdots & w_{\ell,1} & -\frac{1}{2}
  \end{bmatrix}.
\]
Summing Parseval's identity $\|\sigma_n\|^2 = \sum_{\ell=0}^\infty \sum_{k=1}^{a_{\ell,d}} |\sigma_n^{\ell,k}|^2$ over $0 \le n \le N$ gives
\[
  \|\boldsymbol{\sigma}\|_2^2 = \sum_{\ell=0}^\infty \sum_{k=1}^{a_{\ell,d}} \|\boldsymbol{\sigma}^{\ell,k}\|_2^2,
  \qquad
  \|\boldsymbol{f}\|_2^2 = \sum_{\ell=0}^\infty \sum_{k=1}^{a_{\ell,d}} \|\boldsymbol{f}^{\ell,k}\|_2^2.
\]
It follows that, with the matrix $2$-norm on the right,
\begin{equation}
  \label{eq:disk-parseval-reduction}
  \|\mathcal{M}^{-1}\|_{\mathcal{B}(X^{N+1})} = \sup_{\ell \ge 0} \|\mathcal{M}_\ell^{-1}\|_2.
\end{equation}
Thus a constant $C$ independent of $\ell, N$ such that $\|\mathcal{M}_\ell^{-1}\|_2 \le C$ for all $\ell \ge 0$ yields the stability bound $\|\mathcal{M}^{-1}\|_{\mathcal{B}(X^{N+1})} \le C$ for the full convolution system.

The lower triangular Toeplitz matrices $-\mathcal{M}_\ell$ for all step counts have the common \emph{symbol}
\begin{equation}
  \label{eq:disk-modal-symbol}
  M_\ell(\xi) = M_\ell^{(q)}(\xi)
  := \frac{1}{2} - \sum_{j=1}^\infty w_{\ell,j}\xi^j,
  \qquad |\xi| \le 1.
\end{equation}
Using~\eqref{eq:disk-wlm-def} and~\eqref{eq:lambda-q}, interchanging the sums, and applying $|\gamma_{\ell,d}(t)| \le \gamma_{0,d}(t)$ and~\eqref{eq:disk-D-L1}, we obtain for every $\ell \ge 0$ and $h > 0$
\begin{equation}
  \label{eq:disk-wlm-summable}
  \begin{aligned}
    \sum_{j=1}^\infty \bigl|w_{\ell,j}\bigr|
    &\le h \sum_{i=0}^q \bigl|L_i^{(q)}(1)\bigr|
         \sum_{j=i+1}^\infty \int_0^1 \bigl|\gamma_{\ell,d}\bigl((j-1-i+\zeta)h\bigr)\bigr|\dd\zeta \\
    &= \Lambda_q \int_0^\infty |\gamma_{\ell,d}(t)|\dd t
     \le \frac{1}{2}\Lambda_q < \infty.
  \end{aligned}
\end{equation}
The series~\eqref{eq:disk-modal-symbol} therefore converges absolutely and uniformly on $|\xi| \le 1$. In particular, $M_\ell$ is continuous on $|\xi| \le 1$ and holomorphic in the open disk, where $\operatorname{Re}(M_\ell)$ is harmonic.

The following lemma reduces the uniform inverse bound for the modal convolution matrices to estimating the minimum of $\operatorname{Re}(M_\ell(\xi))$ on $|\xi| \le 1$. This removes the matrix dimension $N+1$ from the estimate.

\begin{lemma}
\label{lem:disk-symbol-to-matrix}
Fix the extrapolation degree $q \ge 0$, the spherical harmonic degree $\ell \ge 0$, the step size $h > 0$, and a constant $C > 0$. Suppose that the symbol~\eqref{eq:disk-modal-symbol} satisfies
\begin{equation}
  \label{eq:disk-re-lower}
  \operatorname{Re}\bigl(M_\ell(\ee^{\ii\theta})\bigr) \ge \frac{1}{C},
  \qquad \forall \theta \in [-\pi, \pi].
\end{equation}
Then, for every $N \ge 0$, the finite lower triangular Toeplitz matrix $\mathcal{M}_\ell \in \mathbb{C}^{(N+1)\times(N+1)}$ satisfies
\[
  \|\mathcal{M}_\ell^{-1}\|_2 \le C.
\]
In particular, if~\eqref{eq:disk-re-lower} holds uniformly for $\ell \ge 0$, then~\eqref{eq:disk-parseval-reduction} gives $\|\mathcal{M}^{-1}\|_{\mathcal{B}(X^{N+1})} \le C$.
\end{lemma}

\begin{proof}
Given $\boldsymbol{u} = (u_0, \dots, u_N)^\top \in \mathbb{C}^{N+1}$, define $p(\xi) := \sum_{k=0}^N u_k\xi^k$ and set $u_k = 0\ (k > N)$. Since the series for $M_\ell(\xi)$ converges absolutely on $|\xi| \le 1$, the Cauchy product formula gives
\[
  M_\ell(\xi)p(\xi)
  = \frac{1}{2}\sum_{k=0}^N u_k\xi^k
    - \sum_{j=1}^\infty \sum_{k=0}^N w_{\ell,j} u_k \xi^{j+k} =
    \sum_{k=0}^\infty \left( \frac{1}{2}u_k - \sum_{j=1}^k w_{\ell,j}u_{k-j}\right)\xi^k.
\]
The first $N+1$ coefficients are precisely $(-\mathcal{M}_\ell\boldsymbol{u})_k$.
Setting $\xi = \ee^{\ii\theta}$, multiplying by $\ee^{-\ii n\theta}$, and integrating over $\theta \in [-\pi, \pi]$, we obtain by Fourier orthogonality
\[
  (-\mathcal{M}_\ell\boldsymbol{u})_n
  = \frac{1}{2\pi}\int_{-\pi}^{\pi} M_\ell(\ee^{\ii\theta}) p(\ee^{\ii\theta})\ee^{-\ii n\theta}\dd\theta,
  \qquad 0 \le n \le N.
\]
With the standard inner product $\langle \boldsymbol{v}, \boldsymbol{u}\rangle := \sum_{n=0}^N v_n\overline{u_n}$ on $\mathbb{C}^{N+1}$, this yields
\begin{align*}
  \langle -\mathcal{M}_\ell\boldsymbol{u}, \boldsymbol{u}\rangle
  &= \sum_{n=0}^N (-\mathcal{M}_\ell\boldsymbol{u})_n \overline{u_n}
  = \frac{1}{2\pi}\int_{-\pi}^{\pi} M_\ell(\ee^{\ii\theta}) p(\ee^{\ii\theta})\sum_{n=0}^N \overline{u_n}\ee^{-\ii n\theta}\dd\theta \\
  &= \frac{1}{2\pi}\int_{-\pi}^{\pi} M_\ell(\ee^{\ii\theta})\,|p(\ee^{\ii\theta})|^2\dd\theta.
\end{align*}
Taking real parts and using~\eqref{eq:disk-re-lower} and Parseval's identity gives
\[
  \operatorname{Re}\langle -\mathcal{M}_\ell\boldsymbol{u}, \boldsymbol{u}\rangle
  \ge \frac{1}{2\pi C}\int_{-\pi}^{\pi} |p(\ee^{\ii\theta})|^2\dd\theta
  = \frac{1}{C}\|\boldsymbol{u}\|_2^2.
\]
By Cauchy--Schwarz, $\frac{1}{C}\|\boldsymbol{u}\|_2^2 \le \operatorname{Re}\langle -\mathcal{M}_\ell\boldsymbol{u}, \boldsymbol{u}\rangle \le \|\mathcal{M}_\ell\boldsymbol{u}\|_2\|\boldsymbol{u}\|_2$. Thus $\|\boldsymbol{u}\|_2 \le C\|\mathcal{M}_\ell\boldsymbol{u}\|_2$ for all $\boldsymbol{u} \in \mathbb{C}^{N+1}$. The matrix $\mathcal{M}_\ell$ is lower triangular with constant diagonal $-\frac{1}{2}$ and hence invertible, so $\|\mathcal{M}_\ell^{-1}\|_2 \le C$.
\end{proof}

To obtain a stability threshold for a fixed dimension $d \ge 2$ and degree $q \ge 0$, it now suffices to find $h_0 > 0$ and $C > 0$ such that
\[
  \operatorname{Re}\bigl(M_\ell(\ee^{\ii\theta})\bigr) \ge \frac{1}{C}
\]
uniformly for $\ell \ge 0$, $0 < h \le h_0$, and $\theta \in [-\pi, \pi]$. Taking absolute values term by term gives only
\[
  \operatorname{Re}\bigl(M_\ell(\xi)\bigr)
  = \frac{1}{2} - \operatorname{Re}\left(\sum_{j=1}^{\infty} w_{\ell,j}\xi^j\right)
  \ge \frac{1}{2} - \sum_{j=1}^{\infty}|w_{\ell,j}|
  \ge \frac{1}{2} - \frac{\Lambda_q}{2}
  \le 0,
\]
which provides no positive lower bound. We next exploit the spectral structure of the modal kernels to obtain a sharper estimate.

\subsection{Minimum real part of the symbol}
\label{subsec:disk-general}

We will show that for all integers $d \ge 2$ and $q \ge 0$, all spherical harmonic degrees $\ell \ge 0$, and every step size $h > 0$, the minimum of $\operatorname{Re}(M_\ell(\xi))$ over the closed unit disk is attained at $\xi=-1$. In other words,
\[
  \operatorname{Re}\bigl(M_\ell(\xi)\bigr)
  \ge M_\ell(-1),
  \qquad \forall\, |\xi| \le 1.
\]
Together with the Bessel integral representation derived below, this reduces the stability analysis to estimating a one-dimensional integral.

To obtain a convenient expression for $M_\ell(\xi)$, set $P^{(q)}(x, \xi) := \sum_{i=0}^q L_i^{(q)}(x)\xi^i$. Substituting~\eqref{eq:disk-wlm-def} into~\eqref{eq:disk-modal-symbol} and interchanging summation and integration gives
\begin{equation}
  \begin{aligned}
  \label{eq:disk-symbol-panel}
  M_\ell(\xi)
  &= \frac{1}{2} + h \int_0^1 \sum_{i=0}^q \sum_{j=i+1}^\infty \gamma_{\ell,d}\bigl((j - 1 - i + \zeta)h\bigr)L_i^{(q)}(1 - \zeta)\xi^j\dd\zeta \\
  &= \frac{1}{2} + h\int_0^1 \xi P^{(q)}(1-\zeta, \xi)\sum_{k=0}^\infty \gamma_{\ell,d}\bigl((k+\zeta)h\bigr)\xi^k\dd\zeta,
  \qquad |\xi| \le 1.
  \end{aligned}
\end{equation}
Introduce the dimension parameter and the real order of the Bessel function,
\[
  \alpha := \frac{d - 2}{2} \ge 0,
  \qquad
  \nu := \ell + \alpha \ge 0.
\]
The next lemma expresses the modal kernel $\gamma_{\ell,d}(t)$ as a continuous superposition with nonnegative spectral weight $J_\nu(\sqrt{\lambda})^2$.

\begin{lemma}
\label{lem:disk-gammam-spectral}
Let $d \ge 2$. For $\ell \ge 0$ and $t > 0$, set $\alpha = (d-2)/2$ and $\nu = \ell + \alpha$. The modal kernel $\gamma_{\ell,d}(t)$ defined in~\eqref{eq:disk-modal-kernel} admits the spectral representation
\begin{equation}
  \label{eq:gammam-spectral}
  \gamma_{\ell,d}(t)
  = \frac{1}{2}\int_0^\infty (1 + \alpha - \lambda t)\ee^{-\lambda t} J_\nu(\sqrt{\lambda})^2\dd\lambda,
  \qquad t > 0,
\end{equation}
where $J_\nu$ is the Bessel function of the first kind of order $\nu$, real-valued for $\lambda > 0$ (see~\citep[Eq.~(10.2.2)]{Olver2010}).
\end{lemma}

\begin{proof}
For $\nu \ge 0$ define
\begin{equation}
  \label{eq:disk-Fm-def}
  F_\nu(t) := \ee^{-1/(2t)} I_\nu\!\left(\frac{1}{2t}\right),
  \qquad t > 0,
\end{equation}
and set $F_\nu(0) = 0$. Here $I_\nu$ is the modified Bessel function of the first kind of order $\nu$.
We first show that
\[
  \gamma_{\ell,d}(t)
  = \left(t\frac{\mathrm d}{\mathrm dt}+\frac d2\right)\frac{F_\nu(t)}{2t}
  = \frac{1}{2}F_\nu'(t) + \frac{\alpha}{2t}F_\nu(t).
\]
Observe that
\begin{align*}
  \gamma_{\ell,d}(t) &=\left(t\frac{\mathrm d}{\mathrm dt}+\frac d2\right) \Bigg[ \frac{\omega_{d-1}\ee^{-1/(2t)}}{(4\pi t)^{d/2}}
  \int_{-1}^1 \ee^{\frac{u}{2t}} P_{\ell,d-1}(u) (1-u^2)^{(d-3)/2}\dd u \Bigg].
\end{align*}
Thus it suffices to show that the expression in brackets equals $F_\nu(t)/(2t)$. Set $z = 1/(2t)$. Integrating by parts using the Rodrigues formula~\eqref{eq:gegenbauer-def} for the Gegenbauer polynomials gives
\begin{align*}
  \int_{-1}^1 \ee^{zu} P_{\ell,d-1}(u) (1-u^2)^{(d-3)/2}\dd u
  &= \frac{z^\ell}{2^\ell} \frac{\Gamma(\frac{d-1}{2})}{\Gamma(\nu + \frac{1}{2})} \int_{-1}^1 \ee^{zu} (1-u^2)^{\nu - 1/2}\dd u \\
  &= 2^\alpha \sqrt{\pi} \Gamma\biggl(\frac{d-1}{2}\biggr) z^{-\alpha} I_\nu(z),
\end{align*}
where the second equality follows from~\citep[Eq.~(10.32.2)]{Olver2010}. The formula for $\omega_{d-1}$ now gives the claim.

Weber's second exponential integral~\citep[Eq.~(10.22.67)]{Olver2010} gives a spectral representation of $F_\nu$ with nonnegative weight,
\begin{equation}
  \label{eq:Fm-spectral}
  F_\nu(t)
  = t\int_0^\infty \ee^{-\lambda t} J_\nu(\sqrt{\lambda})^2\dd\lambda,
  \qquad t > 0.
\end{equation}
Differentiating under the integral sign with respect to $t$ and substituting into $\gamma_{\ell,d}(t) = \frac{1}{2}F_\nu'(t) + \frac{\alpha}{2t}F_\nu(t)$ gives~\eqref{eq:gammam-spectral}.
\end{proof}

In~\eqref{eq:gammam-spectral} the integrand is the product of the nonnegative weight $J_\nu(\sqrt{\lambda})^2$ and the elementary function $(1 + \alpha - \lambda t)\ee^{-\lambda t}$. If we can express the symbol~\eqref{eq:disk-symbol-panel} as a superposition with the same weight $J_\nu(\sqrt{\lambda})^2$, we can minimize $\operatorname{Re}(M_\ell(\xi))$ by minimizing the contribution of each $\lambda > 0$ separately.
Lemma~\ref{lem:disk-symbol-spectral} gives such a representation in which these contributions are \emph{independent of the spherical harmonic degree $\ell$}. We first establish a useful bound on $F_\nu(t)$.

\begin{lemma}
\label{lem:Fnu-bound}
For any $t > 0$ and $\nu \ge 0$, the function $F_\nu(t)$ defined in~\eqref{eq:disk-Fm-def} satisfies
\begin{equation}
  \label{eq:F0-gaussian}
  0 < F_\nu(t) \le F_0(t) \le \frac{\sqrt{\pi}}{2}\sqrt{t}.
\end{equation}
\end{lemma}

\begin{proof}
Monotonicity of the modified Bessel function in its order~\citep[\S 10.37]{Olver2010} and continuity at $\nu = 0$ from the power series~\citep[Eq.~(10.25.2)]{Olver2010} give $0 < F_\nu(t) \le F_0(t)$.
The integral representation of $I_0$ in~\citep[Eq.~(10.32.3)]{Olver2010} and the inequality $1-\cos\psi \ge 2\psi^2/\pi^2$ for $\psi\in[-\pi,\pi]$ yield
\[
  F_0(t)
  = \frac{1}{2\pi}\int_{-\pi}^{\pi} \ee^{-(1-\cos\psi)/(2t)}\dd\psi
  \le \frac{1}{2\pi}\int_{-\infty}^{\infty} \ee^{-\psi^2/(\pi^2 t)}\dd\psi
  = \frac{\sqrt{\pi}}{2}\sqrt{t}.
  \qedhere
\]
\end{proof}

\begin{lemma}
\label{lem:disk-symbol-spectral}
Let $d \ge 2$. For any extrapolation degree $q \ge 0$, spherical harmonic degree $\ell \ge 0$, and step size $h > 0$, set $\alpha = (d-2)/2$ and $\nu = \ell + \alpha$. For $|\xi| < 1$ the symbol $M_\ell(\xi)$ has the spectral representation
\begin{equation}
  \label{eq:disk-symbol-spectral}
  M_\ell(\xi) = \frac{1}{2} + \frac{h}{2}\int_0^\infty J_\nu(\sqrt{\lambda})^2
  \bigl[Z_q(\lambda h, \xi) + \alpha W_q(\lambda h, \xi)\bigr]\dd\lambda,
\end{equation}
where the two scalar functions, independent of $\ell$ and $d$, are
\begin{align}
  Z_q(a, \xi) &:= \int_0^1 \sum_{k=0}^\infty \xi^{k+1} P^{(q)}(1-\zeta, \xi)
  \bigl[1 - a(k + \zeta)\bigr]\ee^{-a(k+\zeta)}\dd\zeta,
  \label{eq:Zq-def} \\
  W_q(a, \xi) &:= \int_0^1 \sum_{k=0}^\infty \xi^{k+1} P^{(q)}(1-\zeta, \xi)\ee^{-a(k+\zeta)}\dd\zeta.
  \label{eq:ball-exponential-symbol}
\end{align}
For each fixed $a > 0$, both series converge absolutely and uniformly in $\zeta \in [0, 1]$ and $|\xi| \le 1$. Thus $Z_q(a, \xi)$ and $W_q(a, \xi)$ are well defined for $a > 0$ and $|\xi| \le 1$. The integral on the right of~\eqref{eq:disk-symbol-spectral} converges absolutely for each $|\xi| < 1$.
\end{lemma}

\begin{proof}
Fix $a > 0$. By~\eqref{eq:lambda-q} we have $|P^{(q)}(1-\zeta, \xi)| \le \Lambda_q$. Hence for all $\zeta \in [0, 1]$ and $|\xi| \le 1$,
\begin{align*}
  \bigl|\xi^{k+1} P^{(q)}(1-\zeta, \xi)\bigl[1 - a(k + \zeta)\bigr]\ee^{-a(k+\zeta)}\bigr|
  &\le \Lambda_q \bigl[1 + a(k + 1)\bigr]\ee^{-ak},\\
  \bigl|\xi^{k+1} P^{(q)}(1-\zeta, \xi)\ee^{-a(k+\zeta)}\bigr| &\le \Lambda_q \ee^{-ak}.
\end{align*}
Since $\ee^{-a} < 1$, the Weierstrass test gives absolute and uniform convergence of the series in $k$ in~\eqref{eq:Zq-def} and~\eqref{eq:ball-exponential-symbol} for $\zeta \in [0, 1]$ and $|\xi| \le 1$.

Next, for every $t > 0$, the elementary bound $|1 + \alpha - v|\ee^{-v} \le (1 + \alpha + v)\ee^{-v} \le (2 + \alpha)\ee^{-v/2}$ and Lemma~\ref{lem:Fnu-bound} give
\[
  \int_0^\infty |1 + \alpha - \lambda t|\ee^{-\lambda t} J_\nu(\sqrt{\lambda})^2\dd\lambda
  \le (2 + \alpha)\cdot \frac{2}{t} F_\nu\!\left(\frac{t}{2}\right)
  \le (2 + \alpha)\sqrt{\frac{\pi}{2}}\, t^{-1/2}.
\]
Fix $|\xi| < 1$. For each $k \ge 0$ and $\zeta \in (0, 1]$, taking $t = (k + \zeta)h$ in this estimate gives
\begin{align*}
  &\frac{h}{2}\int_0^1 \sum_{k=0}^\infty \int_0^\infty
    \bigl|\xi^{k+1} P^{(q)}(1-\zeta, \xi)\bigl[1 + \alpha - \lambda h(k + \zeta)\bigr]\ee^{-\lambda h(k+\zeta)} J_\nu(\sqrt{\lambda})^2\bigr|
    \dd\lambda\dd\zeta \\
  &\qquad \le \frac{h}{2}\Lambda_q (2 + \alpha)\sqrt{\frac{\pi}{2}} \sum_{k=0}^\infty |\xi|^{k+1} \int_0^1 \frac{\dd\zeta}{\sqrt{(k + \zeta)h}}
    \le (2 + \alpha)\Lambda_q \sqrt{\frac{\pi h}{2}}\,\frac{|\xi|}{1 - |\xi|} < \infty.
\end{align*}
Substitute the spectral representation~\eqref{eq:gammam-spectral} of Lemma~\ref{lem:disk-gammam-spectral} into~\eqref{eq:disk-symbol-panel}. Fubini's theorem allows us to interchange $\int_0^1 \sum_{k=0}^\infty$ and $\int_0^\infty \dd\lambda$. This proves~\eqref{eq:disk-symbol-spectral} and the absolute convergence of the integral on its right for $|\xi| < 1$.
\end{proof}

\begin{remark}
Although $Z_q(a,\xi)$ and $W_q(a,\xi)$ are well defined for each $a > 0$ on $|\xi| \le 1$, the spectral representation~\eqref{eq:disk-symbol-spectral} need not hold throughout $|\xi| \le 1$.
Indeed, take $d = 2$, $\ell = 0$, $a > 0$, and $\xi = 1$. Since $P^{(q)}(x, 1) = 1$, direct evaluation of~\eqref{eq:Zq-def} gives $Z_q(a, 1) = 0$. The right-hand side of~\eqref{eq:disk-symbol-spectral} then equals $1/2$.
On the other hand, the original symbol formula~\eqref{eq:disk-symbol-panel} and the total mass~\eqref{eq:disk-D-L1} of the zero-mode kernel give
\[
  M_0(1)
  = \frac{1}{2}
    + \int_0^\infty \gamma_{0,2}(t)\dd t
  = 1.
\]
Thus interchanging time and spectral integration at $\xi = 1$ can actually change the value of the integral.

We do not need~\eqref{eq:disk-symbol-spectral} on the whole of $|\xi| \le 1$. In Theorem~\ref{thm:disk-worst-point} we approach the boundary along the negative real axis, setting $\xi = -\rho$ and letting $\rho \uparrow 1$. This yields the spectral representation at $\xi = -1$, from which we show that for $|\xi| < 1$,
\[
  \operatorname{Re}\bigl(M_\ell(\xi)\bigr)
  \ge M_\ell(-1).
\]
Continuity of $M_\ell$ on $|\xi| \le 1$ then extends the inequality to all of $|\xi| \le 1$ without an interchange of integrals at $\xi = 1$.
\end{remark}

Since $J_\nu(\sqrt{\lambda})^2 \ge 0$ and $\alpha \ge 0$, it suffices to prove for all $|\xi| \le 1$ and $a > 0$ that $\operatorname{Re} Z_q(a, \xi) \ge Z_q(a, -1)$ and $\operatorname{Re} W_q(a, \xi) \ge W_q(a, -1)$. The continuity of $M_\ell(\xi)$ on the closed unit disk then gives $\operatorname{Re}(M_\ell(\xi)) \ge M_\ell(-1)$. The next lemma establishes both bounds.

\begin{lemma}
\label{lem:disk-Zq-minimum}
For every integer $q \ge 0$ and every $a > 0$, the functions $Z_q(a,\xi)$ and $W_q(a,\xi)$ defined by~\eqref{eq:Zq-def} and~\eqref{eq:ball-exponential-symbol} satisfy
\begin{equation}
  \label{eq:disk-Zq-min}
  \operatorname{Re} Z_q(a,\xi) \ge Z_q(a,-1),
  \qquad
  \operatorname{Re} W_q(a,\xi) \ge W_q(a,-1),
  \qquad |\xi| \le 1.
\end{equation}
\end{lemma}

\begin{proof}
Set $r=\ee^{-a}\in(0,1)$ and use the Newton form of the extrapolation polynomial,
\begin{equation}
  \label{eq:newton-P}
  P^{(q)}(x,\xi)
  = \sum_{j=0}^q b_j(x)(1-\xi)^j,
  \qquad
  b_j(x)=\binom{x+j-1}{j}.
\end{equation}
Define
\begin{equation}
  \label{eq:Uj-Vj-def}
  \begin{aligned}
    U_j(a) &:= \int_0^1 b_j'(1-\zeta)
      \ee^{-a\zeta}\dd\zeta,\qquad
    V_j(a) &:= \int_0^1 \zeta b_j'(1-\zeta)
      \ee^{-a\zeta}\dd\zeta,
  \end{aligned}
  \qquad j\ge1.
\end{equation}
Clearly $0\le U_j\le1$ and $V_j\ge0$.

Substituting~\eqref{eq:newton-P} into the definitions of $Z_q$ and $W_q$, integrating by parts, and summing the geometric series gives
\begin{equation}
  \label{eq:disk-Zq-form}
  \begin{aligned}
    Z_0(a,\xi)&=r\frac{\xi(1-\xi)}{(1-r\xi)^2},\\
    Z_q(a,\xi)
    &= [rU_1+(1-r)V_1]
       \frac{\xi(1-\xi)}{(1-r\xi)^2}
    +r(1-U_1+V_1)
       \frac{\xi(1-\xi)^2}{(1-r\xi)^2}\\
    &\quad +\sum_{j=2}^q
       \left[
         -r(1-U_j)\frac{\xi^2(1-\xi)^j}{(1-r\xi)^2}
         +V_j\frac{\xi(1-\xi)^j}{1-r\xi}
       \right],\qquad q \ge 1.
  \end{aligned}
\end{equation}
We also have
\[
  W_q(a,\xi)
  =\sum_{j=0}^q
    \left(\int_0^1\ee^{-a\zeta}b_j(1-\zeta)\dd\zeta\right)
    \frac{\xi(1-\xi)^j}{1-r\xi}.
\]

Using the M\"obius transformation
\[
  w(\xi)=\frac{1-\xi}{1-r\xi},
  \qquad
  \left|w(\xi)-\frac{1}{1+r}\right|
  \le\frac{1}{1+r},
  \qquad |\xi|\le1,
\]
we verify directly that for $|\xi| = 1$,
\begin{align*}
  \operatorname{Re}
  \frac{\xi(1-\xi)}{(1-r\xi)^2}
  &\ge -\frac{2}{(1+r)^2},\\
  \operatorname{Re}
  \frac{\xi(1-\xi)^2}{(1-r\xi)^2}
  &\ge -\frac{4}{(1+r)^2},\\
  \operatorname{Re}
  \frac{-\xi^2(1-\xi)^j}{(1-r\xi)^2}
  &\ge -\frac{2^j}{(1+r)^2},
  \qquad j\ge2,\\
  \operatorname{Re}
  \frac{\xi(1-\xi)^j}{1-r\xi}
  &\ge -\frac{2^j}{1+r},
  \qquad j\ge0.
\end{align*}
Each inequality is an equality at $\xi=-1$. By the minimum principle for harmonic functions, the inequalities hold throughout $|\xi|\le 1$.
The expansions of $Z_q$ and $W_q$ are nonnegative linear combinations of these rational functions. This proves both inequalities.
\end{proof}

We can now characterize the minimum real part of the symbol for every dimension $d \ge 2$, extrapolation degree $q \ge 0$, spherical harmonic degree $\ell \ge 0$, and step size $h > 0$.

\begin{theorem}
\label{thm:disk-worst-point}
Let $d \ge 2$. For any $q \ge 0$, $\ell \ge 0$, and $h > 0$, set $\alpha = (d-2)/2$ and $\nu = \ell + \alpha$. The symbol~\eqref{eq:disk-symbol-panel} satisfies
\begin{equation}
  \label{eq:disk-worst-point}
  \min_{|\xi| \le 1} \operatorname{Re}\bigl(M_\ell(\xi)\bigr)
  = M_\ell(-1)
  = \frac{1}{2} + \frac{h}{2}\int_0^\infty J_\nu(\sqrt{\lambda})^2
    \bigl[Z_q(\lambda h, -1) + \alpha W_q(\lambda h, -1)\bigr]\dd\lambda.
\end{equation}
\end{theorem}

\begin{proof}
We first establish~\eqref{eq:disk-symbol-spectral} at the endpoint $\xi = -1$. For $0 < \rho < 1$, Lemma~\ref{lem:disk-symbol-spectral} gives
\[
  M_\ell(-\rho)
  = \frac{1}{2} + \frac{h}{2}\int_0^\infty J_\nu(\sqrt{\lambda})^2
    \bigl[Z_q(\lambda h, -\rho) + \alpha W_q(\lambda h, -\rho)\bigr]\dd\lambda.
\]
As $\rho \to 1^-$, continuity of $M_\ell$ on $|\xi| \le 1$ implies that the left-hand side tends to $M_\ell(-1)$. In the integrand on the right, write $a = \lambda h$. Taking absolute values in~\eqref{eq:disk-Zq-form} and~\eqref{eq:ball-exponential-symbol} and using $0 < \rho < 1$, $1 + \rho \ee^{-a} \ge 1$, and $0 \le U_j(a) \le 1$ gives
\begin{align*}
  \bigl|Z_0(\lambda h, -\rho)\bigr| &\le 2\ee^{-a}, \\
  \bigl|Z_q(\lambda h, -\rho)\bigr|
  &\le 2(2^q + 1)\ee^{-a} + 6 V_1(a) + \sum_{j=2}^q 2^j V_j(a)
  \qquad (q \ge 1), \\
  \bigl|W_q(\lambda h, -\rho)\bigr|
  &= \frac{\rho}{1 + \rho\ee^{-a}}\left|\int_0^1 \ee^{-a\zeta} P^{(q)}(1-\zeta, -\rho)\dd\zeta\right|
   \le \Lambda_q \int_0^1 \ee^{-a\zeta}\dd\zeta.
\end{align*}
Since $\ee^{-a} \le \int_0^1 \ee^{-a\zeta}\dd\zeta$ and $V_j(a) \le \bigl(\max_{x \in [0, 1]} b_j'(x)\bigr)\int_0^1 \ee^{-a\zeta}\dd\zeta$, each right-hand side is bounded independently of $\rho$ by a constant times $\int_0^1 \ee^{-\lambda h\zeta}\dd\zeta$. By Tonelli's theorem, Weber's formula~\eqref{eq:Fm-spectral}, and Lemma~\ref{lem:Fnu-bound},
\begin{equation}
  \label{eq:ball-Wq-weight-bound}
  h\int_0^\infty J_\nu(\sqrt{\lambda})^2 \int_0^1 \ee^{-\lambda h\zeta}\dd\zeta\dd\lambda
  = \int_0^1 \frac{F_\nu(h\zeta)}{\zeta}\dd\zeta
  \le \frac{\sqrt{\pi h}}{2}\int_0^1 \frac{\dd\zeta}{\sqrt{\zeta}}
  = \sqrt{\pi h} < \infty.
\end{equation}
By dominated convergence and the continuity of $Z_q(a, \cdot)$ and $W_q(a, \cdot)$ on $|\xi| \le 1$, letting $\rho \to 1^-$ proves the second equality in~\eqref{eq:disk-worst-point}. Now Lemmas~\ref{lem:disk-symbol-spectral} and~\ref{lem:disk-Zq-minimum} together with $J_\nu(\sqrt{\lambda})^2 \ge 0$ and $\alpha \ge 0$ give, for every $|\xi| < 1$,
\[
  \operatorname{Re}\bigl(M_\ell(\xi)\bigr) \ge M_\ell(-1).
\]
Continuity of $M_\ell$ on the closed disk $|\xi| \le 1$ extends this inequality to all of $|\xi| \le 1$.
\end{proof}

\section{Exact characterization of stability on the unit ball}
\label{sec:exact-characterization}
We give a necessary and sufficient condition for stability of the Adams--Bashforth scheme $\schemeE_q$ on the unit ball and a formula for the optimal constant. We then establish uniform small-step stability in all dimensions and derive sharper analytic bounds for low-order schemes in two dimensions. Finally, we exclude high modes and characterize the critical step size in arbitrary dimension.

\subsection{Stability for small time steps}

\begin{theorem}
\label{thm:stability-equivalence}
Fix the dimension $d \ge 2$, extrapolation degree $q \ge 0$, and step size $h > 0$. On the unit ball $\mathbb{B}^d$, the Adams--Bashforth scheme $\schemeE_q$, that is, the convolution system~\eqref{eq:mature-conv}, is stable if and only if $\inf_{\ell \ge 0} M_\ell(-1) > 0$. When the scheme is stable, the optimal stability constant is
\begin{equation}
  \label{eq:exact-stability-constant}
  \sup_{N \ge 0} \|\mathcal{M}^{-1}\|_{\mathcal{B}(X^{N+1})}
  = \frac{1}{\inf_{\ell \ge 0} M_\ell(-1)}.
\end{equation}
\end{theorem}

\begin{proof}
We first prove necessity and the lower bound on the optimal constant. Suppose that $\schemeE_q$ is stable and set $C := \sup_{N \ge 0}\|\mathcal{M}^{-1}\|_{\mathcal{B}(X^{N+1})} < \infty$. By~\eqref{eq:disk-parseval-reduction}, for every $\ell \ge 0$ and $N \ge 0$ we have $\|\mathcal{M}_\ell^{-1}\|_2 \le C$. Fix $\ell \ge 0$ and $\xi \in [-1, 0)$ and take the trial vector $\boldsymbol{v} = (1, \xi^{-1}, \dots, \xi^{-N})^\top \in \mathbb{C}^{N+1}$. The definitions of $\mathcal{M}_\ell$ and $M_\ell(\xi)$ give
\[
  (\mathcal{M}_\ell\boldsymbol{v})_n
  + M_\ell(\xi)v_n
  = -\sum_{j=n+1}^\infty w_{\ell,j}\xi^{j-n},
  \qquad 0 \le n \le N.
\]
By absolute summability of the convolution weights~\eqref{eq:disk-wlm-summable},
\[
  \bigl|(\mathcal{M}_\ell\boldsymbol{v})_n + M_\ell(\xi)v_n\bigr|
  \le \sum_{j=n+1}^\infty |w_{\ell,j}|
  \to 0, \qquad n \to \infty.
\]
Since $\|\boldsymbol{v}\|_2^2 \ge N + 1$, convergence of the Ces\`aro means gives
\[
  \frac{\|\mathcal{M}_\ell\boldsymbol{v}
    + M_\ell(\xi)\boldsymbol{v}\|_2}
    {\|\boldsymbol{v}\|_2} \to 0,
  \qquad N \to \infty.
\]
It follows that
\[
  \frac{1}{C}
  \le \lim_{N \to \infty}
    \frac{\|\mathcal{M}_\ell\boldsymbol{v}\|_2}
         {\|\boldsymbol{v}\|_2}
  = |M_\ell(\xi)|.
\]
The function $M_\ell$ is real and continuous on $[-1, 0]$, and $M_\ell(0) = \frac{1}{2} > 0$. Hence $M_\ell(\xi) \ge \frac{1}{C}$ for all $\xi \in [-1, 0)$. In particular,
\[
  \inf_{\ell \ge 0} M_\ell(-1) \ge \frac{1}{C} > 0,
\]
which gives the lower bound $C \ge \bigl(\inf_{\ell \ge 0} M_\ell(-1)\bigr)^{-1}$.

For sufficiency and the matching upper bound, suppose that $\delta := \inf_{\ell \ge 0} M_\ell(-1) > 0$. By Theorem~\ref{thm:disk-worst-point}, for all $\ell \ge 0$ and $|\xi| \le 1$ we have $\operatorname{Re}(M_\ell(\xi)) \ge M_\ell(-1) \ge \delta$. Lemma~\ref{lem:disk-symbol-to-matrix} now gives
\[
  \sup_{N \ge 0} \|\mathcal{M}^{-1}\|_{\mathcal{B}(X^{N+1})} \le \frac{1}{\delta} = \frac{1}{\inf_{\ell \ge 0} M_\ell(-1)} < \infty.
\]
Thus $\schemeE_q$ is stable. Together with the lower bound, this proves~\eqref{eq:exact-stability-constant}.
\end{proof}

We next obtain a uniform lower bound for $M_\ell(-1)$ when $h$ is sufficiently small.

\begin{proposition}
\label{prop:symbol-lower-bound}
Let $d \ge 2$ be an integer and let $D = \mathbb{B}^d$. For any integer $q \ge 0$ and any step size $h$ satisfying
$
  0 < h < \frac{36 \cdot 4^{-q}}{49\pi(d - 1)^2}
$,
the symbol at $\xi = -1$ satisfies the uniform lower bound
\begin{equation}
  \label{eq:symbol-lower-bound}
  \inf_{\ell \ge 0} M_\ell(-1) \ge \frac{1}{2} - \frac{7\sqrt{\pi}}{12}(d - 1)2^q\sqrt{h} > 0.
\end{equation}
\end{proposition}

\begin{proof}
Fix $\ell \ge 0$ and $h > 0$, and set $\alpha = (d-2)/2$ and $\nu = \ell + \alpha$. We first estimate the contribution of $Z_q$ in~\eqref{eq:disk-worst-point}. For $a > 0$, write $r = \ee^{-a}$. Setting $\xi = -1$ in~\eqref{eq:disk-Zq-form}, collecting terms, and using $U_j(a), V_j(a) \ge 0$ gives
\[
  -\frac{1}{2}Z_q(a, -1)
  = \frac{r\bigl[2^q - \sum_{j=1}^q 2^{j-1} U_j(a)\bigr]}{(1+r)^2}
    + \frac{\sum_{j=1}^q 2^{j-1} V_j(a)}{1+r}
  \le 2^q \frac{r}{(1+r)^2} + \sum_{j=1}^q 2^{j-1} V_j(a).
\]
For the first term, the inequality $(1+r)^2 > 1 + 2r \ge 2\sqrt{2r}$, Weber's formula~\eqref{eq:Fm-spectral}, and Lemma~\ref{lem:Fnu-bound} give
\[
  h\int_0^\infty J_\nu(\sqrt{\lambda})^2 \frac{\ee^{-\lambda h}}{(1 + \ee^{-\lambda h})^2}\dd\lambda
  \le \frac{1}{2\sqrt{2}}\cdot 2 F_\nu\!\left(\frac{h}{2}\right)
  \le \frac{1}{\sqrt{2}}\cdot \frac{\sqrt{\pi}}{2}\sqrt{\frac{h}{2}}
  = \frac{\sqrt{\pi}}{4}\sqrt{h}.
\]
For each $1 \le j \le q$ in the second term, we have $0 \le b_j(x) \le x$ on $x \in [0, 1]$. Using~\eqref{eq:Fm-spectral}, Lemma~\ref{lem:Fnu-bound}, and integration by parts gives
\begin{align*}
  h\int_0^\infty J_\nu(\sqrt{\lambda})^2 V_j(\lambda h)\dd\lambda
  &= \int_0^1 b_j'(1-\zeta) F_\nu(h\zeta)\dd\zeta
   \le \frac{\sqrt{\pi h}}{2}\int_0^1 b_j'(1-\zeta)\sqrt{\zeta}\dd\zeta \\
  &= \frac{\sqrt{\pi h}}{4}\int_0^1 \frac{b_j(1-\zeta)}{\sqrt{\zeta}}\dd\zeta
   \le \frac{\sqrt{\pi h}}{4}\int_0^1 \frac{1-\zeta}{\sqrt{\zeta}}\dd\zeta
   = \frac{\sqrt{\pi}}{3}\sqrt{h}.
\end{align*}
Since $\sum_{j=1}^q 2^{j-1} = 2^q - 1 < 2^q$, we obtain
\[
  -\frac{h}{2}\int_0^\infty J_\nu(\sqrt{\lambda})^2 Z_q(\lambda h, -1)\dd\lambda
  \le \frac{7\sqrt{\pi}}{12}\, 2^q\sqrt{h}.
\]
We next estimate the second contribution in~\eqref{eq:disk-worst-point}. By~\eqref{eq:ball-exponential-symbol},
\[
  -W_q(\lambda h, -1)
  = \frac{1}{1 + \ee^{-\lambda h}}\int_0^1 \ee^{-\lambda h\zeta} P^{(q)}(1-\zeta, -1)\dd\zeta.
\]
For $\zeta \in [0, 1]$ we have $0 \le P^{(q)}(1-\zeta, -1) = \sum_{j=0}^q b_j(1-\zeta)2^j \le \Lambda_q = 2^{q+1} - 1 < 2 \cdot 2^q$. Hence~\eqref{eq:ball-Wq-weight-bound} gives
\[
  -\frac{\alpha h}{2}\int_0^\infty J_\nu(\sqrt{\lambda})^2 W_q(\lambda h, -1)\dd\lambda
  \le \frac{\alpha}{2}\Lambda_q \sqrt{\pi h}
  \le \alpha\sqrt{\pi}\, 2^q\sqrt{h}.
\]
Combining the two estimates in Theorem~\ref{thm:disk-worst-point} and using $1 + 2\alpha = d - 1$ and $\alpha \ge 0$, we obtain for every $\ell \ge 0$
\[
  M_\ell(-1)
  \ge \frac{1}{2} - \left(\frac{7}{12} + \alpha\right)\sqrt{\pi}\, 2^q\sqrt{h}
  \ge \frac{1}{2} - \frac{7\sqrt{\pi}}{12}(d - 1)2^q\sqrt{h} > 0.\qedhere
\]
\end{proof}

\begin{corollary}
\label{cor:small-step-stability}
Fix the dimension $d \ge 2$ and extrapolation degree $q \ge 0$. For any step-size bound $h_0$ satisfying $0 < h_0 < \frac{36 \cdot 4^{-q}}{49\pi(d - 1)^2}$, set
\[
  C(h_0) := \left[\frac{1}{2} - \frac{7\sqrt{\pi}}{12}(d - 1)2^q\sqrt{h_0}\right]^{-1}.
\]
Then for all $0 < h \le h_0$, $N \ge 0$, and $\boldsymbol{f} \in X^{N+1}$, the solution of $\schemeE_q$ satisfies
\[
  \|\boldsymbol{\sigma}\|_2
  \le C(h_0) \|\boldsymbol{f}\|_2.
\]
In particular, choosing $h_0 = \frac{4^{-q}}{18(d - 1)^2}$ gives the bound $\|\boldsymbol{\sigma}\|_2 \le 4\|\boldsymbol{f}\|_2$ independently of $d$ and $q$.
\end{corollary}

\begin{proof}
For all $0 < h \le h_0$, Proposition~\ref{prop:symbol-lower-bound} gives
\[
  \inf_{\ell \ge 0} M_\ell(-1)
  \ge \frac{1}{2} - \frac{7\sqrt{\pi}}{12}(d - 1)2^q\sqrt{h_0}
  = C(h_0)^{-1} > 0.
\]
Theorem~\ref{thm:stability-equivalence} now yields $\|\boldsymbol{\sigma}\|_2 \le C(h_0)\|\boldsymbol{f}\|_2$. For $h_0 = \frac{4^{-q}}{18(d - 1)^2}$ we have $\frac{7\sqrt{\pi}}{12\sqrt{18}} < \frac{1}{4}$, so $C(h_0) < 4$.
\end{proof}

For the scheme $\schemeE_q$, define the critical step size by
\begin{align}
  \label{eq:critical-step-def}
  h_q^* := \inf\Bigl\{h > 0 : \inf_{\ell \ge 0} M_\ell(-1; h) \le 0\Bigr\}
  \qquad (\inf\emptyset := +\infty).
\end{align}
The following corollary shows that the critical step size is finite for every AB scheme $\schemeE_q$ of order greater than one ($q \ge 1$).

\begin{corollary}
\label{cor:finite-critical-step}
For every dimension $d\ge2$ and extrapolation degree $q\ge1$, the critical step size of $\schemeE_q$ on the unit ball satisfies
\[
  0<h_q^*<\infty.
\]
\end{corollary}

\begin{proof}
Corollary~\ref{cor:small-step-stability} gives $h_q^*>0$.
For the constant mode, the symbol formula~\eqref{eq:disk-symbol-panel} gives
\[
  \lim_{h\to\infty}M_0(-1;h)
  =\frac12-\frac{\Lambda_q}{2}
  =1-2^q<0.
\]
Thus the scheme is unstable for all sufficiently large $h$, so $h_q^*<\infty$.
\end{proof}

\subsection{Sharper analytic bounds for low-order schemes in two dimensions}
\label{subsec:disk-tight}

Corollary~\ref{cor:small-step-stability} applies to all dimensions $d \ge 2$ and degrees $q \ge 0$. However, estimating $-\frac{1}{2}Z_q(a, -1)$ term by term in Proposition~\ref{prop:symbol-lower-bound} makes the step-size threshold $\frac{4^{-q}}{18(d - 1)^2}$ conservative at low orders. On the unit disk $D = \mathbb{B}^2$ ($\alpha = 0$), we construct a nonnegative exponential envelope for the practical cases $q = 1, 2, 3$. We can then use $F_\ell \le F_0$ and the monotonicity of $F_0$ to cover all modes $\ell \ge 0$ and the entire step-size interval at once. This gives improved step-size bounds and small stability constants in closed form, without numerical quadrature.

For $d = 2$ we have $\alpha = 0$ and $\nu = \ell$. With $K_q(a) := -\frac{1}{2}Z_q(a, -1)$, the minimum real part in~\eqref{eq:disk-worst-point} reduces to
\begin{equation}
  \label{eq:disk-Kq-def}
  \min_{|\xi| \le 1}\operatorname{Re}\bigl(M_\ell(\xi)\bigr)
  = M_\ell(-1)
  = \frac{1}{2} - h\int_0^\infty J_\ell(\sqrt{\lambda})^2 K_q(\lambda h)\dd\lambda.
\end{equation}

\begin{lemma}
\label{lem:disk-positive-envelope}
For $q = 1, 2, 3$, define the nonnegative, nonincreasing polynomials on $[0, 1]$ by
\begin{equation}
  \label{eq:disk-rhoq-def}
  \rho_q(\zeta)
  := \sum_{j=1}^q 2^{j-1} b_j'(1 - \zeta),
  \qquad
  b_j(x) = \binom{x + j - 1}{j}.
\end{equation}
Then, for all $a > 0$,
\begin{equation}
  \label{eq:disk-positive-envelope}
  K_q(a)
  \le c_q \ee^{-a/3} + \int_0^{1/3} \zeta \rho_q(\zeta)\ee^{-a\zeta}\dd\zeta,
\end{equation}
where $c_1 = \frac{59}{100}$, $c_2 = \frac{9}{8}$, and $c_3 = \frac{21}{10}$.
\end{lemma}

The proof of Lemma~\ref{lem:disk-positive-envelope} is given in Appendix~\ref{app:disk-tech}.

\begin{lemma}
\label{lem:disk-positive-spectral}
On the unit disk $D = \mathbb{B}^2$, for $q = 1, 2, 3$, any degree $\ell \ge 0$, and $0 < h \le h_q$, we have
\begin{equation}
  \label{eq:disk-positive-spectral}
  M_\ell(-1) \ge \frac{1}{2} - \varepsilon_q(h_q),
  \qquad
  \varepsilon_q(h) := 3c_q F_0\!\left(\frac{h}{3}\right) + \int_0^{1/3} \rho_q(\zeta) F_0(h\zeta)\dd\zeta.
\end{equation}
\end{lemma}

\begin{proof}
Inserting~\eqref{eq:disk-positive-envelope} into~\eqref{eq:disk-Kq-def} and applying Weber's formula~\eqref{eq:Fm-spectral} gives
\begin{align*}
  M_\ell(-1)
  &\ge \frac{1}{2}
     - c_q h \int_0^\infty J_\ell(\sqrt{\lambda})^2 \ee^{-\lambda h/3}\dd\lambda
     - h \int_0^\infty \int_0^{1/3} J_\ell(\sqrt{\lambda})^2 \zeta \rho_q(\zeta)\ee^{-\lambda h\zeta}\dd\zeta\dd\lambda \\
  &= \frac{1}{2} - 3c_q F_\ell\!\left(\frac{h}{3}\right) - \int_0^{1/3} \rho_q(\zeta) F_\ell(h\zeta)\dd\zeta.
\end{align*}
Lemma~\ref{lem:Fnu-bound} gives $F_\ell \le F_0$. The representation $F_0(t) = \frac{1}{2\pi}\int_{-\pi}^{\pi} \ee^{-(1-\cos\psi)/(2t)}\dd\psi$ shows that $F_0$ is increasing on $(0, \infty)$. Thus $0 < h \le h_q$ implies~\eqref{eq:disk-positive-spectral}.
\end{proof}

The bound~\eqref{eq:disk-positive-spectral} is uniform over $\ell \ge 0$, so an estimate of $\varepsilon_q(h)$ suffices to give an explicit uniform lower bound for $M_\ell(-1)$. The next lemma uses the three-term upper bound for $F_0$ in Appendix~\ref{app:disk-tech} to obtain a closed-form bound for $\varepsilon_q(h)$.

\begin{lemma}
\label{lem:disk-eps-bound}
For $q = 1, 2, 3$, write the polynomials~\eqref{eq:disk-rhoq-def} as $\rho_q(\zeta) = \sum_{j=0}^{q-1} \rho_{q,j}\zeta^j$ and define, for $s \ge 0$,
\begin{equation}
  \label{eq:disk-Aq-def}
  A_q(s)
  := \frac{3c_q}{3^s} + \int_0^{1/3} \rho_q(\zeta)\zeta^s\dd\zeta
   = \frac{3c_q}{3^s} + \sum_{j=0}^{q-1} \frac{\rho_{q,j}}{(s + j + 1)3^{s + j + 1}}.
\end{equation}
Then for every $h > 0$ the quantity $\varepsilon_q(h)$ in~\eqref{eq:disk-positive-spectral} satisfies
\begin{equation}
  \label{eq:disk-eps-bound}
  \varepsilon_q(h)
  \le \overline{\varepsilon}_q(h)
  := \sqrt{\frac{h}{\pi}}\left[
       A_q\!\left(\frac{1}{2}\right)
       + \frac{h}{4} A_q\!\left(\frac{3}{2}\right)
       + \frac{9 h^2}{32} A_q\!\left(\frac{5}{2}\right)
     \right]
     + \frac{801 h^3}{20\pi\ee^3} A_q(3).
\end{equation}
\end{lemma}

\begin{proof}
Since $\rho_q(\zeta) \ge 0$ for $\zeta \in [0, \frac{1}{3}]$ and $c_q > 0$, we may insert the bound from Appendix~\ref{app:disk-tech} (Lemma~\ref{lem:app-F0-est}, equation~\eqref{eq:app-F0-three-term}) into~\eqref{eq:disk-positive-spectral}. Termwise integration gives~\eqref{eq:disk-eps-bound}.
\end{proof}

The function $\overline{\varepsilon}_q(h)$ is strictly increasing for $h > 0$, with $\overline{\varepsilon}_q(0^+) = 0$ and $\overline{\varepsilon}_q(+\infty) = +\infty$. Thus the equation $\overline{\varepsilon}_q(\overline{h}_q) = \frac{1}{2}$ has a unique positive root for each degree. The roots are
\begin{equation}
  \label{eq:disk-hbar}
  \overline{h}_1 \approx 0.525092, \qquad
  \overline{h}_2 \approx 0.132241, \qquad
  \overline{h}_3 \approx 0.033263.
\end{equation}
By Theorem~\ref{thm:stability-equivalence} and Lemmas~\ref{lem:disk-positive-spectral} and~\ref{lem:disk-eps-bound}, for any upper bound $h_q$ satisfying $0 < h_q < \overline{h}_q$, the solution of $\schemeE_q$ obeys the following estimate for all $0 < h \le h_q$, $N \ge 0$, and $\boldsymbol{f} \in X^{N+1}$,
\[
  \|\boldsymbol{\sigma}\|_2 \le C(h_q)\|\boldsymbol{f}\|_2,
  \qquad
  C(h_q) := \left[\frac{1}{2} - \overline{\varepsilon}_q(h_q)\right]^{-1}.
\]
Table~\ref{tab:disk-tight} gives two representative choices of $(h_q, C)$, with constants rounded up from the closed-form expression. The first gives small stability constants at practical step sizes. The second allows step sizes closer to the limit $\overline{h}_q$ of the estimate.

\begin{table}[htbp]
\centering
\caption{Two choices of stability parameters for low-order Adams--Bashforth schemes on the unit disk.}
\label{tab:disk-tight}
\begin{tabular*}{0.85\linewidth}{@{\extracolsep{\fill}}ccccc@{}}
\toprule
& \multicolumn{2}{c}{Small constants}
& \multicolumn{2}{c}{Larger steps} \\
\cmidrule(lr){2-3}
\cmidrule(lr){4-5}
$q$ & $h_q$ & $C$ & $h_q$ & $C$ \\
\midrule
$1$ & $1/8$  & $4$  & $1/2$   & $72$ \\
$2$ & $1/24$ & $5$  & $1/8$   & $71$ \\
$3$ & $1/80$ & $6$  & $3/100$ & $40$ \\
\bottomrule
\end{tabular*}
\end{table}

\subsection{Critical step size}

The previous two subsections established uniform small-step stability in arbitrary dimension and sharper analytic bounds for low orders in two dimensions. To determine the critical step size of $\schemeE_q$ in dimension $d \ge 2$ and assess the sharpness of these bounds, we can evaluate the one-dimensional integral $M_\ell(-1) = M_\ell(-1;h)$ to high precision and locate the first zero. Proposition~\ref{lem:disk-high-mode-exclusion} shows that only finitely many low spherical harmonic degrees need to be considered for any $d \ge 2$ and $q \ge 0$.

\begin{proposition}
\label{lem:disk-high-mode-exclusion}
Fix $d \ge 2$. On the unit ball $\mathbb{B}^d$, for every $q \ge 0$, $\ell \ge 1$, and $h > 0$, with $\alpha = \frac{d-2}{2}$, we have
\begin{equation}
  \label{eq:disk-high-mode-gap}
  M_\ell(-1) \ge \frac{1}{2} - \frac{2^{q+1}-1}{\ell + \alpha}\left( \frac{1}{\ee} + \frac{\alpha}{2} \right).
\end{equation}
\end{proposition}

\begin{proof}
The result follows from~\citep[Eq.~(10.22.57)]{Olver2010} and the bounds $aZ_q(a,-1) \ge -2\Lambda_q / \ee$ and $aW_q(a,-1) \ge -\Lambda_q$.
\end{proof}

Define the mode cutoff
\[
  L_{d,q} := \left\lfloor 2(2^{q+1}-1)\left(\frac{1}{\ee} + \frac{\alpha}{2}\right) - \alpha \right\rfloor + 1 \ge 1.
\]
For all $\ell \ge L_{d,q}$ and $h > 0$, equation~\eqref{eq:disk-high-mode-gap} gives the uniform positive lower bound
\[
  \delta_1 := \frac{1}{2} - \frac{2^{q+1}-1}{L_{d,q} + \alpha}\left(\frac{1}{\ee} + \frac{\alpha}{2}\right) > 0.
\]
Together with Corollary~\ref{cor:finite-critical-step}, this gives, for $q \ge 1$, the following expression for the critical step size~\eqref{eq:critical-step-def},
\[
  h_q^* = \min\left\{h > 0 : \min_{0 \le \ell < L_{d,q}} M_\ell(-1; h) = 0\right\}.
\]
Combining this result with Corollary~\ref{cor:small-step-stability} gives uniform stability on every interval of positive step sizes whose upper endpoint lies strictly below the critical step size.

\begin{corollary}
\label{cor:subcritical-uniform-stability}
Fix the dimension $d \ge 2$ and the extrapolation degree $q \ge 0$. For any $0 < H < h_q^*$ there is a constant $C > 0$ depending only on $d$, $q$, and $H$ such that for all $0 < h \le H$, $N \ge 0$, and $\boldsymbol{f} \in X^{N+1}$, the solution of $\schemeE_q$ satisfies
\[
  \|\boldsymbol{\sigma}\|_2 \le C \|\boldsymbol{f}\|_2.
\]
\end{corollary}

\begin{proof}
Set $h_0 := \frac{4^{-q}}{18(d - 1)^2}$. If $H \le h_0$, Corollary~\ref{cor:small-step-stability} allows us to take $C = 4$.
Now suppose that $H > h_0$. On $(0, h_0]$, Corollary~\ref{cor:small-step-stability} gives the stability constant $4$.
On the compact interval $[h_0, H]$ the continuous functions $h \mapsto M_\ell(-1; h)$ are strictly positive, so
\[
  \delta_2 := \min_{0 \le \ell < L_{d,q}} \min_{h \in [h_0, H]} M_\ell(-1; h) > 0.
\]
By Theorem~\ref{thm:stability-equivalence}, the scheme $\schemeE_q$ is stable on $[h_0, H]$ with constant $\max\{\delta_1^{-1}, \delta_2^{-1}\}$ uniform in $h$ and $N$. Taking $C := \max\{4, \delta_1^{-1}, \delta_2^{-1}\}$ proves the result.
\end{proof}

On the unit disk ($d = 2$, $\alpha = 0$), the cutoffs for $q = 1, 2, 3$ are $L_{2,1} = 3$, $L_{2,2} = 6$, and $L_{2,3} = 12$, respectively. We computed the critical step sizes in Table~\ref{tab:critical-steps} by numerical root finding applied to the spectral integrals~\eqref{eq:disk-worst-point} for these low modes.

\begin{table}[htbp]
\centering
\caption{Numerically computed critical step sizes $h_q^*$ and first unstable modes for low-order Adams--Bashforth schemes on the unit disk.}
\label{tab:critical-steps}
\begin{tabular*}{0.65\linewidth}{@{\extracolsep{\fill}}cccc@{}}
\toprule
$q$ & $L_{2,q}$ & $h_q^*$ & First unstable mode $\ell$ \\
\midrule
$1$ & $3$  & $0.687668$  & $0$ \\
$2$ & $6$  & $0.211062$  & $1$ \\
$3$ & $12$ & $0.055235$  & $0$ \\
\bottomrule
\end{tabular*}
\end{table}

The critical step sizes of $\schemeE_q$ for $q = 1, 2, 3$ are all finite. For $q = 2$, the numerical results identify $\ell = 1$ as the first unstable mode, ahead of the constant mode $\ell = 0$. Thus even on the unit disk it does not suffice to check the constant mode alone. Comparison with Section~\ref{subsec:disk-tight}, equation~\eqref{eq:disk-hbar}, shows that the analytic envelope bounds $\overline{h}_q$ reach approximately $76\%$, $63\%$, and $60\%$ of the respective critical step sizes $h_q^*$. These ratios quantify the sharpness of the envelope estimate. The definition of $h_q^*$ identifies the first loss of stability and does not rule out a return to stability at larger step sizes.

\section{Unconditional stability of the forward Euler scheme}
\label{sec:ball-euler}
The preceding section established a stability criterion for $\schemeE_q$ on the unit ball and gave finite critical step sizes for the low-order schemes $\schemeE_q$ with $q = 1, 2, 3$ on the unit disk.
For forward Euler, $\schemeE_0$, we can prove more. Fix any dimension $d \ge 2$ and any $h_0 > 0$. For every $0 < h \le h_0$ we have $\|\boldsymbol{\sigma}\|_2 \le \widetilde{C}_d(h_0)\|\boldsymbol{f}\|_2$. Thus the upper limit on the step size can be arbitrarily large, with a stability constant $\widetilde{C}_d(h_0)$ depending only on the dimension $d$ and the upper limit $h_0$.

\begin{lemma}
\label{lem:FE-nonzero-mode}
Let $q = 0$. For every dimension $d \ge 2$, degree $\ell \ge 1$, number of time steps $N \ge 0$, and step size $h > 0$, we have
\begin{align}
  \label{eq:FE-nonzero-mode}
  M_\ell(-1) \ge \frac{d-1}{d2^d}.
\end{align}
\end{lemma}

\begin{proof}
By~\eqref{eq:disk-modal-symbol} and~\eqref{eq:disk-wlm-summable}, it suffices to show that
\[
  \int_0^\infty |\gamma_{\ell,d}(t)|\dd t \le \frac{1}{2} - \frac{d-1}{d2^d}.
\]
By the definition~\eqref{eq:disk-modal-kernel} of the modal kernel, for every $\ell \ge 1$ we have
\begin{align*}
  \gamma_{\ell,d}(t) &= \frac{\omega_{d-1}}{2t(4\pi t)^{d/2}}\int_{-1}^1 (1-u)(\ee^{-\frac{1-u}{2t}} - \ee^{-1/t})P_{\ell,d-1}(u)(1-u^2)^{(d-3)/2}\dd u\\
  &\qquad + \frac{\omega_{d-1} \ee^{-1/t}}{2t(4\pi t)^{d/2}}\int_{-1}^1 (1-u)P_{\ell,d-1}(u)(1-u^2)^{(d-3)/2}\dd u.
\end{align*}
The integral in the second term equals $-\omega_d/(d\omega_{d-1})$ for $\ell = 1$ and $0$ for $\ell \ge 2$. Using $|P_{\ell,d-1}| \le 1$ and the identity $\int_{-1}^1 (1-u)(1-u^2)^{(d-3)/2}\dd u = \frac{\omega_d}{\omega_{d-1}}$ gives
\begin{align*}
  |\gamma_{\ell,d}(t)| &\le \frac{\omega_{d-1}}{2t(4\pi t)^{d/2}}\int_{-1}^1 (1-u)(\ee^{-\frac{1-u}{2t}} - \ee^{-1/t})(1-u^2)^{(d-3)/2}\dd u + \frac{1}{d}\frac{\omega_{d} \ee^{-1/t}}{2t(4\pi t)^{d/2}}\\
  &= \gamma_{0,d}(t) - \frac{d-1}{d}\frac{\omega_{d} \ee^{-1/t}}{2t(4\pi t)^{d/2}}.
\end{align*}
Integrating both sides and using $\int_0^\infty \gamma_{0,d}(t)\dd t = 1/2$ and $\int_0^\infty \frac{\omega_{d} \ee^{-1/t}}{2t(4\pi t)^{d/2}}\dd t = 2^{-d}$ proves the desired inequality.
\end{proof}

The right-hand side of~\eqref{eq:FE-nonzero-mode} is independent of $h$, so the lower bound is uniform for $h > 0$. For $\ell = 0$, however, the lower bound for $M_0(-1)$ depends on $h$. The resulting stability constant therefore depends on $h$ as well.

\begin{lemma}
\label{lem:FE-zero-mode}
Let $q = 0$. For every $d \ge 2$ and $h > 0$, the zero mode $\ell = 0$ satisfies
\begin{align}
  \label{eq:FE-zero-mode}
  \frac{\eta(d/2)\ee^{-1/h}} {2^{d-1}\Gamma(1+d/2)}h^{-d/2} \leq M_0(-1) \leq\frac{\eta(d/2)} {2^{d-1}\Gamma(1+d/2)}h^{-d/2},
\end{align}
where $\eta(s) = \sum_{n=1}^\infty (-1)^{n-1}n^{-s}$ is the Dirichlet eta function.
\end{lemma}

\begin{proof}
For $q = 0$, the weights~\eqref{eq:disk-wlm-def} reduce to $w_{0,j} = -\int_{(j-1)h}^{jh}\gamma_{0,d}(t)\dd t$. Since $\int_0^\infty \gamma_{0,d}(t)\dd t = 1/2$, we have
\[
M_0(-1) = \frac{1}{2} - \sum_{j=1}^\infty (-1)^j w_{0,j}
= \sum_{j=1}^\infty [1 + (-1)^j] \int_{(j-1)h}^{jh}\gamma_{0,d}(t)\dd t
= 2\sum_{j=1}^\infty \int_{(2j-1)h}^{2jh}\gamma_{0,d}(t)\dd t.
\]
By~\eqref{eq:disk-modal-kernel}, using $P_{0,d-1} \equiv 1$ and $\ee^{-\frac{1-u}{2t}} \ge \ee^{-1/t}$ gives
\[
  \gamma_{0,d}(t) \ge \frac{\omega_{d-1}\ee^{-1/t}}{2t(4\pi t)^{d/2}} \int_{-1}^1(1-u) (1-u^2)^{(d-3)/2}\dd u = \frac{\ee^{-1/t}}{2^d\Gamma(d/2)t^{1+d/2}}.
\]
On each interval $[(2j-1)h, 2jh]$ we have $\ee^{-1/t} \ge \ee^{-1/h}$. Integrating gives the lower bound in~\eqref{eq:FE-zero-mode}. The upper bound follows in the same way from $\ee^{-\frac{1-u}{2t}} \le 1$.
\end{proof}

We can now prove that for any fixed step size $h > 0$, the forward Euler scheme $\schemeE_0$ is stable on the unit ball.

\begin{theorem}
\label{thm:FE-stability-per-h}
Let $d \ge 2$ be an integer, fix $h > 0$, and set $D = \mathbb{B}^d$ and $X = L^2(\mathbb{S}^{d-1})$. For any $N \ge 0$ and $\boldsymbol{f} \in X^{N+1}$, the solution $\boldsymbol{\sigma}$ of the forward Euler ($\schemeE_0$) convolution equation $\mathcal{M}\boldsymbol{\sigma} = \boldsymbol{f}$ satisfies
\begin{align}
  \label{eq:FE-stability-per-h}
  \|\boldsymbol{\sigma}\|_2 \le C_d(h)\|\boldsymbol{f}\|_2,
\end{align}
where
\begin{align}
  \label{eq:FE-constant-per-h}
  C_d(h) := \max\left\{\frac{d2^d}{d-1}, \frac{2^{d-1}\Gamma(1+d/2)}{\eta(d/2)}h^{d/2}\ee^{1/h}\right\}.
\end{align}
\end{theorem}

\begin{proof}
This follows directly from Theorem~\ref{thm:stability-equivalence} and Lemmas~\ref{lem:FE-nonzero-mode} and~\ref{lem:FE-zero-mode}.
\end{proof}

Lemma~\ref{lem:FE-zero-mode} also shows that this constant is asymptotically optimal for large $h$.

\begin{corollary}
\label{cor:FE-constant-optimal}
Under the assumptions of Theorem~\ref{thm:FE-stability-per-h}, let
\begin{align*}
  C_d^*(h) := \sup_{N \ge 0}\| \mathcal{M}^{-1}\|_{\mathcal{B}(X^{N+1})} = \sup_{N \ge 0}\sup_{\ell \ge 0} \|\mathcal{M}_\ell^{-1}\|.
\end{align*}
Then
\begin{align}
  \label{eq:FE-asymptotic}
  C_d(h) \sim C_d^*(h) \sim \frac{2^{d-1}\Gamma(1+d/2)}{\eta(d/2)}h^{d/2},\qquad h \to \infty.
\end{align}
\end{corollary}

\begin{proof}
By Theorem~\ref{thm:stability-equivalence}, for sufficiently large $h$ we have
\[
  C_d^*(h) = \sup_{N \ge 0} \|\mathcal{M}^{-1}\|_{\mathcal{B}(X^{N+1})} = \frac{1}{\inf_{\ell \ge 0} M_\ell(-1)} = \frac{1}{M_0(-1)}.
\]
Lemma~\ref{lem:FE-zero-mode} now gives the result.
\end{proof}

This completes the proof of the uniform bound stated at the beginning of this section.

\section{Finite-time stability on general bounded \texorpdfstring{$C^2$}{C2} domains}
\label{sec:finite-time}

We now consider general bounded $C^2$ domains in any dimension $d \ge 2$. We require neither convexity nor simple connectivity. We prove stability of the Adams--Bashforth scheme $\schemeE_q$, $q \ge 0$, on every finite interval $[0, T]$, uniformly in the step size $h > 0$.

Let $D \subset \mathbb{R}^d$, $d \ge 2$, be a nonempty bounded domain with $C^2$ boundary $\Gamma := \partial D$. Write $B(\boldsymbol{x}, \rho) := \{\boldsymbol{y} \in \mathbb{R}^d : |\boldsymbol{y} - \boldsymbol{x}| < \rho\}$ for the open ball and $|\Gamma \cap B(\boldsymbol{x}, \rho)|$ for the $(d-1)$-dimensional surface measure of the intersection. Define the geometric constants
\begin{equation}
  \label{eq:c2-geom-consts}
  c_\Gamma := \sup_{\substack{\boldsymbol{x}, \boldsymbol{y} \in \Gamma \\ \boldsymbol{x} \ne \boldsymbol{y}}}
    \frac{\bigl|(\boldsymbol{x} - \boldsymbol{y})\cdot \boldsymbol{\nu}(\boldsymbol{y})\bigr|}{|\boldsymbol{x} - \boldsymbol{y}|^2},
  \qquad
  A_\Gamma := \sup_{\substack{\boldsymbol{x} \in \Gamma \\ \rho > 0}}
    \frac{|\Gamma \cap B(\boldsymbol{x}, \rho)|}{\rho^{d-1}}.
\end{equation}
Compactness and $C^2$ regularity of $\Gamma$ imply $0 < c_\Gamma, A_\Gamma < \infty$. Set
\begin{equation}
  \label{eq:a-gamma}
  a_\Gamma := \frac{2^{(d+1)/2}\Gamma\!\left(\frac{d+1}{2}\right)}{\ee\,\pi^{d/2}}\, c_\Gamma A_\Gamma > 0,
\end{equation}

For fixed $s>0$ the double-layer heat kernel is continuous on the compact set $\Gamma\times\Gamma$. Hence the integral operator $\mathcal D(s)$ is well defined and bounded on every $L^r(\Gamma)$, $1\le r\le\infty$. The following lemma bounds its operator norm.
\begin{lemma}
\label{lem:c2-kernel-bound}
Let $D \subset \mathbb{R}^d$, $d \ge 2$, be a nonempty bounded domain with $C^2$ boundary $\Gamma := \partial D$, and let $a_\Gamma$ be given by~\eqref{eq:a-gamma}. For every $1 \le r \le \infty$ and $s > 0$, the operator $\mathcal{D}(s)$ defined by~\eqref{eq:D-op} satisfies
\begin{equation}
  \label{eq:c2-op-bound}
  \bigl\|\mathcal{D}(s)\bigr\|_{\mathcal{B}(L^r(\Gamma))} \le a_\Gamma s^{-1/2}.
\end{equation}
\end{lemma}

\begin{proof}
By~\eqref{eq:kernel-D} and~\eqref{eq:c2-geom-consts} and the inequality $v\ee^{-v} \le \ee^{-1}$ for $v \ge 0$,
\[
  \left|\frac{\partial G(\boldsymbol{x} - \boldsymbol{y}, s)}{\partial \boldsymbol{\nu}(\boldsymbol{y})}\right|
  \le \frac{c_\Gamma |\boldsymbol{x} - \boldsymbol{y}|^2}{2s(4\pi s)^{d/2}}\,\ee^{-|\boldsymbol{x} - \boldsymbol{y}|^2/(4s)}
  \le \frac{4c_\Gamma}{\ee (4\pi s)^{d/2}}\,\ee^{-|\boldsymbol{x} - \boldsymbol{y}|^2/(8s)}.
\]
Using $\ee^{-v} = \int_v^\infty \ee^{-u}\dd u$, Tonelli's theorem, and the definition of $A_\Gamma$ in~\eqref{eq:c2-geom-consts}, we obtain for any $\boldsymbol{x} \in \Gamma$
\begin{align*}
  \int_\Gamma \ee^{-|\boldsymbol{x} - \boldsymbol{y}|^2/(8s)}\dd s(\boldsymbol{y})
  &= \int_0^\infty \ee^{-u}\bigl|\Gamma \cap B(\boldsymbol{x}, \sqrt{8su})\bigr|\dd u \\
  &\le A_\Gamma (8s)^{(d-1)/2} \int_0^\infty \ee^{-u} u^{(d-1)/2}\dd u
   = A_\Gamma (8s)^{(d-1)/2}\Gamma\!\left(\frac{d+1}{2}\right).
\end{align*}
Combining these two estimates and using the symmetry of the pointwise bound in $(\boldsymbol{x}, \boldsymbol{y})$ gives
\[
  \sup_{\boldsymbol{x} \in \Gamma}\int_\Gamma \left|\frac{\partial G(\boldsymbol{x} - \boldsymbol{y}, s)}{\partial \boldsymbol{\nu}(\boldsymbol{y})}\right|\dd s(\boldsymbol{y}) \le a_\Gamma s^{-1/2},
  \qquad
  \sup_{\boldsymbol{y} \in \Gamma}\int_\Gamma \left|\frac{\partial G(\boldsymbol{x} - \boldsymbol{y}, s)}{\partial \boldsymbol{\nu}(\boldsymbol{y})}\right|\dd s(\boldsymbol{x}) \le a_\Gamma s^{-1/2}.
\]
These two estimates bound the operator norms on $L^\infty(\Gamma)$ and $L^1(\Gamma)$, respectively. The Riesz interpolation theorem~\citep[Chapter~2, Theorem~2.1]{Stein2011} now gives~\eqref{eq:c2-op-bound}.
\end{proof}

For $1 \le p, r \le \infty$ and $\boldsymbol{v} = (v_0, \dots, v_N)^\top \in L^r(\Gamma)^{N+1}$, we use the mixed space--time norm $\|\boldsymbol{v}\|_{\ell^p(L^r(\Gamma))} := \bigl(\sum_{n=0}^N \|v_n\|_{L^r(\Gamma)}^p\bigr)^{1/p}$, with the usual convention that for $p = \infty$ the norm is $\max_{0 \le n \le N}\|v_n\|_{L^r(\Gamma)}$.

\begin{theorem}
\label{thm:finite-time}
Let $D \subset \mathbb{R}^d$, $d \ge 2$, be a nonempty bounded domain with $C^2$ boundary $\Gamma := \partial D$, and let $a_\Gamma$ be as in~\eqref{eq:a-gamma}. Fix $q \in \mathbb{Z}_{\ge 0}$, $1 \le p, r \le \infty$, and $T > 0$, and set
\begin{equation}
  \label{eq:finite-time-lambda}
  \lambda := 16\pi \Lambda_q^2 a_\Gamma^2 > 0.
\end{equation}
Then for every step size $h > 0$, every integer $N \ge 0$ satisfying $Nh \le T$, and all data $\boldsymbol{f} \in L^r(\Gamma)^{N+1}$, the solution $\boldsymbol{\sigma} \in L^r(\Gamma)^{N+1}$ of the convolution equation $\mathcal{M}\boldsymbol{\sigma} = \boldsymbol{f}$ satisfies
\begin{equation}
  \label{eq:finite-time-bound}
  \|\boldsymbol{\sigma}\|_{\ell^p(L^r(\Gamma))}
  \le 4\ee^{\lambda T}\|\boldsymbol{f}\|_{\ell^p(L^r(\Gamma))}.
\end{equation}
\end{theorem}

\begin{proof}
Set $u_n := \ee^{-\lambda nh}\sigma_n$ and $g_n := \ee^{-\lambda nh}f_n$ for $0 \le n \le N$. Multiplying the equation in~\eqref{eq:mature-conv} at step $n$ by $\ee^{-\lambda nh}$ gives the weighted convolution system
\[
  -\frac{1}{2} u_n + \sum_{j=1}^n \ee^{-\lambda jh}\mathcal{V}_j u_{n-j} = g_n,
  \qquad 0 \le n \le N.
\]
In~\eqref{eq:Vql-def} write $k := j - 1 - i \ge 0$. For $0 \le i \le q$ and $\zeta \in [0, 1]$ we have $jh = (k + 1 + i)h \ge (k + \zeta)h$, so $\ee^{-\lambda jh} \le \ee^{-\lambda(k + \zeta)h}$. By~\eqref{eq:lambda-q} and Lemma~\ref{lem:c2-kernel-bound}, the substitution $s = (k + \zeta)h$ gives
\begin{align*}
  \sum_{j=1}^\infty \ee^{-\lambda jh}\|\mathcal{V}_j\|_{\mathcal{B}(L^r(\Gamma))}
  &\le h \sum_{k=0}^\infty \int_0^1 \ee^{-\lambda(k + \zeta)h}
       \bigl\|\mathcal{D}\bigl((k + \zeta)h\bigr)\bigr\|_{\mathcal{B}(L^r(\Gamma))}
       \sum_{i=0}^q \bigl|L_i^{(q)}(1 - \zeta)\bigr|\dd\zeta \\
  &\le \Lambda_q a_\Gamma \int_0^\infty \ee^{-\lambda s} s^{-1/2}\dd s
   = \Lambda_q a_\Gamma \sqrt{\frac{\pi}{\lambda}}
   = \frac{1}{4}.
\end{align*}
Young's inequality~\citep[Proposition~1.5.2]{Fischer2016} gives, for every $1 \le p \le \infty$,
\[
  \frac{1}{2}\|\boldsymbol{u}\|_{\ell^p(L^r(\Gamma))}
  \le \|\boldsymbol{g}\|_{\ell^p(L^r(\Gamma))}
    + \frac{1}{4}\|\boldsymbol{u}\|_{\ell^p(L^r(\Gamma))}.
\]
Hence $\|\boldsymbol{u}\|_{\ell^p(L^r(\Gamma))} \le 4\|\boldsymbol{g}\|_{\ell^p(L^r(\Gamma))}$. Removing the exponential weights using $0 \le nh \le Nh \le T$ gives~\eqref{eq:finite-time-bound}.
\end{proof}

\begin{remark}
\label{rem:finite-time-sharpness}
For every higher-order scheme $q \ge 1$, the exponential growth in the final time $T$ in Theorem~\ref{thm:finite-time} is unavoidable in general. Indeed, the proof of Corollary~\ref{cor:finite-critical-step} on the unit ball gives a fixed step size $h_* > 0$ for which $M_0(-1; h_*) < 0$. Since $M_0(\cdot; h_*)$ is real and continuous on $[-1, 0]$ and $M_0(0; h_*) = \frac{1}{2} > 0$, there exists a root $\xi_* \in (-1, 0)$ with $M_0(\xi_*; h_*) = 0$. Take the spatially constant trial sequence $\sigma_n \equiv \xi_*^{-n}$ for $0 \le n \le N$. By~\eqref{eq:disk-modal-conv} and~\eqref{eq:disk-modal-symbol}, the corresponding data are the constant functions $f_n \equiv -\sum_{j=n+1}^\infty w_{0,j}\xi_*^{j-n}$. Using~\eqref{eq:disk-wlm-summable} yields
\[
  \sum_{n=0}^\infty |f_n|
  \le \sum_{j=1}^\infty |w_{0,j}|\sum_{n=0}^{j-1}|\xi_*|^{j-n}
  \le \frac{|\xi_*|}{1 - |\xi_*|}\sum_{j=1}^\infty |w_{0,j}|
  \le \frac{\Lambda_q |\xi_*|}{2(1 - |\xi_*|)}.
\]
For any $1 \le p, r \le \infty$ and $T > 0$, setting $N := \lfloor T / h_* \rfloor$ gives
\[
  \frac{\|\boldsymbol{\sigma}\|_{\ell^p(L^r(\mathbb{S}^{d-1}))}}{\|\boldsymbol{f}\|_{\ell^p(L^r(\mathbb{S}^{d-1}))}}
  \ge \frac{2(1 - |\xi_*|)}{\Lambda_q |\xi_*|^{N+1}}
  \ge \frac{2(1-|\xi_*|)}{\Lambda_q}\,\ee^{\mu T},
\]
where $\mu := h_*^{-1}\ln(1/|\xi_*|)>0$.
Thus, for any $q \ge 1$, the exponential bound of Theorem~\ref{thm:finite-time} cannot be replaced by a subexponential bound over the class of general bounded $C^2$ domains.
\end{remark}

\section{Stability of a fully discrete scheme on the unit disk}
\label{sec:nystrom}

So far we have discretized only in time.
We now consider a simple fully discrete scheme on the unit disk $D = \mathbb{B}^2$ and show that it inherits the long-time stability of the semidiscrete scheme when the spatial mesh is sufficiently fine.
For fixed source and target points, the time dependence of the double-layer heat kernel has the same form on every stationary planar domain.
We can therefore evaluate polynomially weighted integrals over each time panel exactly in terms of exponential integrals, as in~\eqref{eq:expint} for the unit disk.
In space we use a Nystr\"om discretization based on the periodic trapezoidal rule.
To distinguish the two discretization scales, write $\Delta t = h$ for the time step. On $\mathbb{S}^1$ take $N_\Gamma \ge 1$ equally spaced nodes $\theta_m := m\Delta\theta$, $0 \le m \le N_\Gamma - 1$, with mesh spacing $\Delta\theta := 2\pi / N_\Gamma$.
The main result of this section, Theorem~\ref{thm:nystrom-transfer}, shows that no CFL condition couples the time step to the spatial mesh width.

Parametrizing the unit circle $\mathbb{S}^1$ by the polar angle, we obtain from~\eqref{eq:kernel-D} the double-layer heat kernel
\[
  k(\theta - \varphi, t) := -\frac{\sin^2\!\bigl((\theta - \varphi)/2\bigr)}{4\pi t^2}\exp\!\left(-\frac{\sin^2\!\bigl((\theta - \varphi)/2\bigr)}{t}\right),
  \qquad \theta, \varphi \in [0, 2\pi),\quad t > 0.
\]
In view of~\eqref{eq:Vql-def}, for $\theta \ne \varphi$ define the convolution kernel
\[
  V_j(\theta-\varphi) := \Delta t
  \sum_{i=0}^{\min\{q,\,j-1\}}
  \int_0^1
  k\bigl(\theta-\varphi,(j-1-i+\zeta)\Delta t\bigr)
  L_i^{(q)}(1-\zeta)\dd\zeta.
\]
At $\theta = \varphi$ use the continuous extension
\begin{equation}
  \label{eq:nystrom-Vj-diag}
  V_j(0) =
  \begin{cases}
    -\dfrac{1}{4\pi}L_{j-1}^{(q)}(1),
      & 1\le j\le q+1,\\[4pt]
    0, & j\ge q+2.
  \end{cases}
\end{equation}
Each convolution weight $\mathcal{V}_j$ is therefore a periodic convolution operator in space,
\[
  (\mathcal{V}_j v)(\theta)
  = \int_0^{2\pi}
    V_j(\theta-\varphi)v(\varphi)\dd\varphi.
\]
For off-diagonal kernel values, expanding the polynomial on each time panel in powers of time leads to the basic moments
\begin{align}
  \label{eq:expint}
  \int_{t_1}^{t_2} k(\theta-\varphi,t)t^p\dd t
  = -\frac{\sin^2((\theta-\varphi)/2)}{4\pi}
  \left[
    t^{p-1}E_p\Bigl(\frac{\sin^2((\theta-\varphi)/2)}{t}\Bigr)
  \right]_{t_1}^{t_2},
\end{align}
where the exponential integral $E_p(z) := \int_1^\infty s^{-p}\ee^{-zs}\dd s$ can be evaluated using standard numerical libraries.

Let $\widetilde{X} := \mathbb{C}^{N_\Gamma}$ be the discrete space. Applying periodic trapezoidal Nystr\"om quadrature to each $\mathcal{V}_j$ gives the $N_\Gamma \times N_\Gamma$ circulant matrix
\begin{equation}
  \label{eq:nystrom-Vj-def}
  [\widetilde{\mathcal{V}}_j]_{mr} := \Delta\theta\, V_j(\theta_m - \theta_r),
  \qquad 0 \le m, r \le N_\Gamma - 1,\; j \ge 1.
\end{equation}
Replacing $\mathcal{V}_j$ by $\widetilde{\mathcal{V}}_j$ in~\eqref{eq:Mh-def}--\eqref{eq:mature-conv} gives the fully discrete convolution operator $\widetilde{\mathcal{M}}$ on $\widetilde{X}^{N+1}$.

Write the orthonormal discrete Fourier basis as $(e_m)_r := N_\Gamma^{-1/2}\ee^{\ii m\theta_r}$ for $0\le r<N_\Gamma$ and $ -N_\Gamma/2<m\le N_\Gamma/2$. Since the matrices $\widetilde{\mathcal{V}}_j$ are circulant, the basis $\{e_m\}$ diagonalizes them simultaneously,
\[
  \widetilde{\mathcal{V}}_j e_m
  = \widetilde{w}_{m,j}e_m,
  \qquad
  \widetilde{w}_{m,j}
  = \Delta\theta\sum_{r=0}^{N_\Gamma-1}
    V_j(r\Delta\theta)\ee^{-\ii mr\Delta\theta},\qquad j \ge 1.
\]
The fully discrete system thus decouples into independent scalar convolution systems. Denote their matrices by $\widetilde{\mathcal{M}}_m$ and their weights by $\widetilde{w}_{m,j}$. The discrete Parseval identity gives
\[
  \|\widetilde{\mathcal{M}}^{-1}\|_
  {\mathcal{B}(\widetilde{X}^{N+1})}
  = \max_{-N_\Gamma/2<m\le N_\Gamma/2}
    \|\widetilde{\mathcal{M}}_m^{-1}\|_2.
\]

For $t > 0$ and $m \in \mathbb{Z}$ define the continuous and discrete Fourier coefficients
\[
  \widehat{k}_m(t) := \int_{-\pi}^{\pi} k(\theta, t)\,\ee^{-\ii m\theta}\dd\theta,
  \qquad
  \widetilde{k}_m(t) := \Delta\theta\sum_{r=0}^{N_\Gamma - 1} k(r\Delta\theta, t)\,\ee^{-\ii m r\Delta\theta}.
\]
In dimension $d = 2$ the modal kernel satisfies $\gamma_{|m|,2}(t) = -\widehat{k}_m(t)$. By~\eqref{eq:disk-wlm-def} and the diagonal extension~\eqref{eq:nystrom-Vj-diag}, the semidiscrete and fully discrete modal weights are, respectively,
\begin{equation}
  \label{eq:nystrom-wlm-def}
  \begin{aligned}
  w_{|m|,j} &= \Delta t \sum_{i=0}^{\min\{q,\,j-1\}}
  \int_0^1 \widehat{k}_m\bigl((j-1-i+\zeta)\Delta t\bigr) L_i^{(q)}(1-\zeta)\dd\zeta,\\
  \widetilde{w}_{m,j} &= \Delta t \sum_{i=0}^{\min\{q,\,j-1\}}
  \int_0^1 \widetilde{k}_m\bigl((j-1-i+\zeta)\Delta t\bigr) L_i^{(q)}(1-\zeta)\dd\zeta
  + \Delta\theta V_j(0).
  \end{aligned}
\end{equation}

To control the perturbation of the convolution weights under spatial discretization, we estimate the difference between the continuous and discrete Fourier coefficients in $L^1$ with respect to time.

\begin{lemma}
\label{lem:nystrom-aliasing}
For any $N_\Gamma \ge 1$, with $\Delta\theta = 2\pi / N_\Gamma$, and any integer $m$ satisfying $|m| \le N_\Gamma / 2$, we have
\begin{equation}
  \label{eq:nystrom-aliasing}
  \int_0^\infty \bigl|\widetilde{k}_m(t) - \widehat{k}_m(t)\bigr|\dd t
  \le \frac{11}{4}\Delta\theta.
\end{equation}
\end{lemma}

\begin{proof}
Gaussian decay of the double-layer heat kernel $k(\theta,t)$ gives $|\widehat{k}_m(t)|,\,|\widetilde{k}_m(t)| \le \frac{\sqrt{\pi/2}}{\ee}\,t^{-1/2}$. Hence
\[
  |\widetilde{k}_m(t)-\widehat{k}_m(t)|
  \le \frac{\sqrt{2\pi}}{\ee}\,t^{-1/2}.
\]

On the other hand, the aliasing identity~\citep[Theorem~3.3]{Plonka2018} gives
\begin{align*}
  |\widetilde k_m(t)-\widehat k_m(t)|
  &\le \sum_{s\ne0}|\widehat k_{m+sN_\Gamma}(t)|\\
  &\le \|\partial_\theta^2 k(\cdot,t)\|_{L^1(\mathbb{S}^1)} \sum_{s\ne0}\frac1{(m+sN_\Gamma)^2}
  \le \frac{(\Delta\theta)^2}{4} \|\partial_\theta^2 k(\cdot,t)\|_{L^1(\mathbb{S}^1)}.
\end{align*}
Direct estimation using the explicit kernel formula yields
\[
  \|\partial_\theta^2 k(\cdot,t)\|_{L^1(\mathbb{S}^1)}
  \le
  \left(\frac{16}{\ee^2}+\frac12\right)
  \frac{\sqrt{2\pi}}{4}\,t^{-3/2}.
\]
Thus $|\widetilde{k}_m(t) - \widehat{k}_m(t)| \le \bigl(\frac{16}{\ee^2} + \frac{1}{2}\bigr)\frac{\sqrt{2\pi}}{16}\,(\Delta\theta)^2 t^{-3/2}$. Splitting $(0, \infty)$ at $t = (\Delta\theta)^2$ and integrating the two estimates on the respective subintervals yields
\[
  \int_0^\infty \bigl|\widetilde{k}_m(t) - \widehat{k}_m(t)\bigr|\dd t
  \le \left[\frac{2\sqrt{2\pi}}{\ee} + \left(\frac{16}{\ee^2} + \frac{1}{2}\right)\frac{\sqrt{2\pi}}{8}\right]\Delta\theta
  \le \frac{11}{4}\Delta\theta. \qedhere
\]
\end{proof}

\begin{theorem}
\label{thm:nystrom-transfer}
Fix $q\in\mathbb{Z}_{\ge 0}$. Suppose there are constants $H,C>0$ such that for all $0<\Delta t\le H$ and $N\ge 0$ the semidiscrete operator satisfies $\|\mathcal{M}^{-1}\|_{\mathcal{B}(X^{N+1})}\le C$. If the spatial mesh width also satisfies
\[
  \Delta\theta < \frac{1}{3C\Lambda_q},
\]
then the fully discrete operator $\widetilde{\mathcal{M}}$ satisfies
\begin{equation}
  \label{eq:nystrom-inv-bound}
  \|\widetilde{\mathcal{M}}^{-1}\|_
  {\mathcal{B}(\widetilde{X}^{N+1})}
  \le \frac{C}{1-3C\Lambda_q\Delta\theta}.
\end{equation}
\end{theorem}

\begin{proof}

In~\eqref{eq:nystrom-wlm-def}, set $k := j - 1 - i \ge 0$ and change variables to $t = (k + \zeta)\Delta t$. Lemma~\ref{lem:nystrom-aliasing} gives
\begin{align*}
  \sum_{j=1}^\infty \bigl|\widetilde{w}_{m,j} - w_{|m|,j}\bigr|
  &\le \Lambda_q \int_0^\infty \bigl|\widetilde{k}_m(t) - \widehat{k}_m(t)\bigr|\dd t
    + \Delta\theta \sum_{j=1}^\infty \bigl|V_j(0)\bigr|\\
  &\le \Lambda_q\left(\frac{11}{4} + \frac{1}{4\pi}\right)\Delta\theta
  \le 3\Lambda_q\Delta\theta.
\end{align*}
The lower triangular Toeplitz structure gives
\[
  \|\widetilde{\mathcal{M}}_m-\mathcal{M}_{|m|}\|_2
  \le \sum_{j=1}^N
  |\widetilde{w}_{m,j}-w_{|m|,j}|
  \le 3\Lambda_q\Delta\theta.
\]
Since $\|\mathcal{M}_{|m|}^{-1}\|_2\le C$ and $3C\Lambda_q\Delta\theta<1$, the Neumann series estimate applied to the factorization $\widetilde{\mathcal{M}}_m = \mathcal{M}_{|m|}[I + \mathcal{M}_{|m|}^{-1}(\widetilde{\mathcal{M}}_m - \mathcal{M}_{|m|})]$ proves the result.
\end{proof}

Thus, on the unit disk, the long-time stability of the semidiscrete scheme carries over to the fully discrete scheme when periodic trapezoidal Nystr\"om quadrature uses sufficiently many spatial nodes.
The perturbation of the modal convolution matrices is $O(\Delta\theta)$, uniformly in the time step $\Delta t$ and the number of steps $N$.
Consequently, stability requires no CFL condition coupling the time step to the spatial mesh width.

\section{AI-assisted research statement}
\label{sec:AI}
During the development of this work, the authors used AI tools GPT Astra and Gemini Neon in an interactive capacity. The authors and the AI tools engaged in discussions concerning proof strategies and structural approaches to the problem. 
The authors determined the research direction, proposed central ideas from existing works, verified all mathematical arguments, and organized the exposition. AI tools (GPT Astra and Gemini Neon) were used to carry out different proof strategies, assist with mathematical derivations, and help construct the Lean~4 proof scripts. 

The main results (Theorems~\ref{thm:disk-worst-point}, \ref{thm:stability-equivalence}, \ref{thm:FE-stability-per-h}, \ref{thm:finite-time}, and~\ref{thm:nystrom-transfer}, Corollaries~\ref{cor:small-step-stability}, \ref{cor:finite-critical-step}, \ref{cor:subcritical-uniform-stability}, and~\ref{cor:FE-constant-optimal}, and Remark~\ref{rem:finite-time-sharpness}) were formally verified in Lean~4. The authors manually audited all formalized definitions, assumptions, and theorem statements to ensure faithful correspondence with the manuscript, and take full responsibility for all content of the paper.

\section{Conclusions and further discussion}
\label{sec:conclusions}

We have analyzed the stability of Adams--Bashforth schemes for the heat double-layer boundary integral equation. For this class of schemes, our analysis answers two questions posed by Barnett et al.~\citep{Barnett2019}, concerning stability on higher-dimensional unit balls and stability of higher-order explicit time-stepping methods.
On the unit ball in any dimension, we derived a necessary and sufficient condition for long-time stability, explicit ranges of stable step sizes, and a formula for the optimal stability constant.
Forward Euler is unconditionally stable on the unit ball in every dimension. All higher-order AB schemes have a finite critical step size.
We also obtained step-size-independent finite-time stability bounds on general smooth domains and showed that the fully discrete scheme on the unit disk preserves long-time stability without a CFL restriction.

On the ball, the symbols of the Toeplitz convolution matrices play the central role. They characterize stability exactly and reduce the computation of the critical step size to scalar root finding for finitely many modes.

Several questions remain open.
First, on general convex domains, can one obtain explicit stability thresholds in terms of the geometry and the order of the AB scheme?
Second, how do practical space-time discretizations~\citep[see, e.g.,][]{Wang2019,Wang2026} affect stability, particularly when asymptotic expansions are used to handle the singularity of the heat kernel on each time panel and Gaussian quadrature is used in space?
Third, how stable are higher-order explicit schemes on moving boundaries, for instance on a translating ball or a ball with time-dependent radius?
Fourth, how do geometry and topology influence long-time stability on general nonconvex domains?

\section*{Acknowledgments}
The authors were supported in part by National Key Research and Development Program of China under grant
2023YFA1008902, and in part by the National Natural Science Foundation of China
under grant 12301515.

\begin{appendices}
\section{Technical inequalities for the low-order envelope estimates}
\label{app:disk-tech}

This appendix completes the proof of Lemma~\ref{lem:disk-positive-envelope} in Section~\ref{subsec:disk-tight} and establishes the upper bound on $F_0$ needed for Lemma~\ref{lem:disk-eps-bound}.

\begin{proof}[Proof of Lemma~\ref{lem:disk-positive-envelope}]
Substituting $b_1'(x) = 1$, $b_2'(x) = x + \frac{1}{2}$, and $b_3'(x) = \frac{1}{2}x^2 + x + \frac{1}{3}$ into~\eqref{eq:disk-rhoq-def} gives $\rho_1(\zeta) = 1$, $\rho_2(\zeta) = 4 - 2\zeta$, and $\rho_3(\zeta) = \frac{34}{3} - 10\zeta + 2\zeta^2$. All three are nonnegative and nonincreasing on $[0, 1]$.

Fix $q \in \{1, 2, 3\}$ and set $x = \ee^{-a/6} \in (0, 1)$, so that $r = \ee^{-a} = x^6$. From the expansion in the proof of Proposition~\ref{prop:symbol-lower-bound} and the definitions of $U_j, V_j$ in~\eqref{eq:Uj-Vj-def}, we have
\begin{align*}
  &K_q(a) - \int_0^{1/3}\zeta\rho_q(\zeta)\ee^{-a\zeta}\dd\zeta \\
  ={}& \frac{x^6\bigl[2^q - \int_0^1 \rho_q(\zeta)\ee^{-a\zeta}\dd\zeta\bigr]}{(1 + x^6)^2}
       + \frac{\int_{1/3}^1 \zeta\rho_q(\zeta)\ee^{-a\zeta}\dd\zeta - x^6 \int_0^{1/3}\zeta\rho_q(\zeta)\ee^{-a\zeta}\dd\zeta}{1 + x^6}.
\end{align*}
We use convexity and monotonicity of $\zeta \mapsto \ee^{-a\zeta}$ to bound the three integrals on the right. Divide $[0, 1]$ into thirds $I_i = [\frac{i}{3}, \frac{i+1}{3}]$ for $i = 0, 1, 2$. Jensen's inequality on each subinterval gives
\[
  \frac{\int_{I_i} \rho_q(\zeta)\ee^{-a\zeta}\dd\zeta}{\int_{I_i} \rho_q(\zeta)\dd\zeta}
  \ge \ee^{-a\overline{\zeta}_i},
  \qquad
  \overline{\zeta}_i := \frac{\int_{I_i} \zeta \rho_q(\zeta)\dd\zeta}{\int_{I_i} \rho_q(\zeta)\dd\zeta}.
\]
Since $\rho_q$ is nonincreasing, the weighted mean $\overline{\zeta}_i$ is at most the midpoint of $I_i$, namely $\frac{2i+1}{6}$. Thus the first integral has the lower bound
\[
  \int_0^1 \rho_q(\zeta)\ee^{-a\zeta}\dd\zeta
  \ge u_0 x + u_1 x^3 + u_2 x^5,
  \qquad
  u_i := \int_{I_i}\rho_q(\zeta)\dd\zeta.
\]
For the second integral, we bound the convex function from above by its chords on $I_1, I_2$,
\begin{align*}
  \ee^{-a\zeta} &\le (2 - 3\zeta)\ee^{-a/3} + (3\zeta - 1)\ee^{-2a/3}, \qquad \zeta \in I_1, \\
  \ee^{-a\zeta} &\le (3 - 3\zeta)\ee^{-2a/3} + (3\zeta - 2)\ee^{-a}, \qquad \zeta \in I_2.
\end{align*}
Writing $(y)_+ := \max\{y, 0\}$, we obtain the upper bound
\[
  \int_{1/3}^1 \zeta\rho_q(\zeta)\ee^{-a\zeta}\dd\zeta
  \le v_1 x^2 + v_2 x^4 + v_3 x^6,
  \qquad
  v_i := \int_{1/3}^1 \zeta\rho_q(\zeta)\bigl(1 - |3\zeta - i|\bigr)_+\dd\zeta.
\]
For the third integral, monotonicity gives
\[
  \int_0^{1/3}\zeta\rho_q(\zeta)\ee^{-a\zeta}\dd\zeta
  \ge v_0 x^2,
  \qquad
  v_0 := \int_0^{1/3}\zeta\rho_q(\zeta)\dd\zeta.
\]

To prove $c_q x^2 - \bigl[K_q(a) - \int_0^{1/3}\zeta\rho_q(\zeta)\ee^{-a\zeta}\dd\zeta\bigr] \ge 0$ for every $x \in (0, 1]$, insert the three estimates above and multiply both sides by $x^{-2}(1 + x^6)^2$. It suffices to prove the following inequality for a polynomial of degree $12$ with rational coefficients,
\[
  c_q(1 + x^6)^2
  - x^4\left(2^q - \sum_{i=0}^2 u_i x^{2i+1}\right)
  - (v_1 + v_2 x^2 + v_3 x^4 - v_0 x^6)(1 + x^6) \ge 0.
\]
For $q = 1, 2, 3$, direct computation of the rational coefficients gives strictly positive values at both endpoints $x = 0, 1$. A Sturm sequence~\citep[Theorem~2.50]{Basu2006} verifies that there are no real roots in $(0, 1)$. Hence the inequality holds throughout $[0, 1]$.
\end{proof}

The following lemma gives the bound on $F_0$ used in Lemma~\ref{lem:disk-eps-bound}.

\begin{lemma}
\label{lem:app-F0-est}
For every $t > 0$, the function $F_0(t) = \ee^{-1/(2t)}I_0\!\left(\frac{1}{2t}\right) = \frac{2}{\pi}\int_0^1 \ee^{-y^2/t}(1 - y^2)^{-1/2}\dd y$ satisfies
\begin{equation}
  \label{eq:app-F0-three-term}
  F_0(t)
  \le \sqrt{\frac{t}{\pi}}\left(1 + \frac{t}{4} + \frac{9}{32}t^2\right)
    + \frac{89}{60\pi}\left(\frac{3t}{\ee}\right)^3.
\end{equation}
\end{lemma}

\begin{proof}
On $(0,1)$ use the Taylor expansion $(1 - y^2)^{-1/2} = 1 + \frac{1}{2}y^2 + \frac{3}{8}y^4 + y^6 R(y)$, where $R(y) \ge 0$ and $\int_0^1 R(y)\dd y = 89/120$. Substitute into the representation of $F_0$ and extend the first three integrals to $(0,\infty)$. Standard Gaussian moments give the leading terms. For the remainder, integrate over $(0,1)$ and use $y^6\ee^{-y^2/t}\le (3t/\ee)^3$ to obtain the stated bound.
\end{proof}

\end{appendices}

\bibliography{stability-refs}

\end{document}